\documentclass[11pt, a4paper]{article}
\usepackage[a4paper, margin=2.5cm]{geometry}
\usepackage{amsmath, amssymb, amsfonts, amsthm}
\usepackage{booktabs}
\usepackage{hyperref}
\usepackage{dsfont}
\usepackage{graphicx}
\usepackage{algorithm, algorithmic}

\newtheorem{thm}{Theorem}[section]

\newtheorem{cor}[thm]{Corollary}
\theoremstyle{definition}

\newtheorem{assump}[thm]{Assumption}
\theoremstyle{remark}

\newcommand{\R}{\mathbb{R}}

\newcommand{\E}{\mathbb{E}}
\newcommand{\Pee}{\mathbb{P}}
\newcommand{\Var}{\mathrm{Var}}
\newcommand{\Cov}{\mathrm{Cov}}
\newcommand{\Tr}{\mathrm{Tr}}
\newcommand{\erfc}{\mathrm{erfc}}
\newcommand{\dd}{\mathrm{d}}

\newcommand{\bsx}{\boldsymbol{x}}
\newcommand{\bsu}{\boldsymbol{u}}
\newcommand{\bsv}{\boldsymbol{v}}
\newcommand{\bsH}{\boldsymbol{H}}
\newcommand{\wt}{\widetilde}

\newcommand{\tM}{\widetilde{M}}
\newcommand{\hM}{\widehat{M}}
\newcommand{\tY}{\widetilde{Y}}
\newcommand{\hY}{\widehat{Y}}

\newcommand{\tS}{\widetilde{S}}
\newcommand{\caN}{\mathcal{N}}

\newcommand{\err}{\mathrm{err}}
\newcommand{\SNR}{\omega}

\newcommand{\caL}{\mathcal{L}}

\newcommand{\beq}{\begin{equation}}
\newcommand{\eeq}{\end{equation}}

\newcommand{\sech}{\operatorname{sech}}

\title{Optimal weak detection in non-Gaussian spiked random matrix models via joint linear spectral and entrywise statistics}

\author{Hyunsuk Choo\footnote{Department of Mathematical Sciences, KAIST, Daejeon, 34141, Korea \newline email: \texttt{hyunsuk.choo@kaist.ac.kr}},
Yoochan Han\footnote{Department of Mathematical Sciences, KAIST, Daejeon, 34141, Korea \newline email: \texttt{yoochan.han@kaist.ac.kr}},
and Ji Oon Lee\footnote{Department of Mathematical Sciences, KAIST, Daejeon, 34141, Korea \newline email: \texttt{jioon.lee@kaist.edu}}}

\date{\today}

\begin{document}

\maketitle

\begin{abstract}
We study the weak detection problem for both rank-one spiked Wigner matrices and additive rank-one spiked rectangular matrices with non-Gaussian noise in the subcritical regimes. We develop a unified framework in both models by introducing optimal joint statistics for a broad class of priors, based on the linear spectral statistics of the first-score transformed matrix with the entrywise sum of the second-score matrix. We prove that the hypothesis tests based on the proposed statistics achieve the information-theoretic fundamental limits of the Neyman--Pearson likelihood ratio (LR) tests, without requiring prior knowledge of the spike distributions.
\end{abstract}

\section{Introduction}

High-dimensional rank-one signal-plus-noise matrix models are central objects of study in random matrix theory, statistical inference, and spin glass theory. Two canonical families of such models are the symmetric \emph{spiked Wigner model},
\begin{equation} \label{eq:intro_Wigner}
    M = \sqrt{\lambda}\,\bsx\bsx^T + W \in \R^{N \times N},
\end{equation}
where $\bsx \in \R^N$ is a normalized signal vector ($\|\bsx\|_2 = 1$) and $W$ is a symmetric Wigner noise matrix, and the asymmetric \emph{spiked rectangular model},
\begin{equation} \label{eq:intro_rect}
    Y = \sqrt{\lambda}\,\bsu\bsv^T + X \in \R^{K \times N},
\end{equation}
where $\bsu \in \R^K$ and $\bsv \in \R^N$ are normalized signal vectors ($\|\bsu\|_2 = \|\bsv\|_2 = 1$), $X$ is a $K \times N$ noise matrix with independent entries, and $K, N \to \infty$ in the proportional regime $d := K/N \to d_0 \in (0, \infty)$. In both settings, a fundamental statistical task is to test between the null and alternative hypotheses:
\begin{equation} \label{eq:intro_hypotheses}
    \bsH_0 : \lambda = 0, \qquad \bsH_1 : \lambda = \SNR > 0,
\end{equation}
from a single observation of the data matrix $M$ or $Y$.

With a suitable normalization on $W$ and $X$, the BBP transition \cite{BBP2005} occurs at $\SNR_{\mathrm{BBP}}^{\mathrm{Wig}} = 1$ for the spiked Wigner model and at $\SNR_{\mathrm{BBP}}^{\mathrm{rect}} = \sqrt{d_0}$ for the spiked rectangular model. Above this threshold, an outlier eigenvalue separates from the limiting spectral bulk (the Wigner semicircle law or the Marchenko--Pastur law), allowing reliable detection via principal component analysis (PCA).

When the normalized noise entries $\sqrt{N} W_{ij}$ and $\sqrt{N} X_{ij}$ are non-Gaussian with a smooth, positive, symmetric probability density function $p(w)$ on $\R$ (and diagonal density $p_d(w)$ in the Wigner case), it was demonstrated in \cite{lesieur2015mmse,Perry2018} that one can exploit the non-Gaussianity of the noise by applying the entrywise first-score transformation
\begin{equation} \label{eq:intro_first_score}
    h^{(1)}(w) := -\frac{p'(w)}{p(w)}
\end{equation}
prior to spectral analysis. Since the Fisher information of $p$,
\begin{equation} \label{eq:intro_Fisher}
    F_p := \int_{-\infty}^{\infty} \frac{(p'(w))^2}{p(w)}\,\dd w \ge 1,
\end{equation}
and $F_p > 1$ for every non-Gaussian density of unit variance, the entrywise transformation \eqref{eq:intro_first_score} amplifies the effective signal-to-noise ratio by a factor of $F_p$. Consequently, the spectral detection thresholds of the transformed Wigner matrix $\tM$ and the transformed sample covariance matrix $\tS := \tY\tY^T$ are lowered to
\[
    \SNR_{\mathrm{crit}}^{\mathrm{Wig}} = \frac{1}{F_p} \quad \text{and} \quad \SNR_{\mathrm{crit}}^{\mathrm{rect}} = \frac{\sqrt{d_0}}{F_p},
\]
respectively \cite{Perry2018,JungChungLee2021}.

In the \emph{subcritical regime}---namely $0 < \SNR < 1/F_p$ for the spiked Wigner model and $0 < \SNR < \sqrt{d_0}/F_p$ for the spiked rectangular model---no outlier eigenvalue detaches from the bulk even after applying the entrywise first-score transformation, and reliable detection (with total error tending to $0$) is impossible. Instead, one aims for \emph{weak detection}: constructing a hypothesis test whose sum of Type-I and Type-II errors is strictly less than $1$ and asymptotically minimal as the matrix dimensions tend to infinity.

By the Neyman--Pearson lemma, the minimum possible sum of Type-I and Type-II errors is achieved by the likelihood ratio (LR) test. Despite its statistical optimality, evaluating the likelihood ratio $\mathcal{L}(\omega)$ requires integrating over the unknown prior distributions of the latent spikes $\bsx$ or $(\bsu, \bsv)$, rendering it computationally intractable and restrictive in practice. 

A natural prior-free alternative in high-dimensional statistics and machine learning is to use linear spectral statistics (LSS). Spectral methods are computationally efficient and, under Gaussian noise, can be tuned to achieve the information-theoretic limit \cite{ChungLee2022,JungChungLee2021}. When dealing with non-Gaussian noise, it is possible to leverage entrywise preprocessing via the first-score transformation matrix $\tM$ or $\tS = \tY\tY^T$ \cite{Perry2018}. However, a fundamental limitation arises: for general non-Gaussian noise, the optimal LSS test based on the first-score transformed matrix can be suboptimal. We quantify the exact loss in asymptotic testing performance and characterize all noise densities for which this loss vanishes.

\subsection{Summary of Main Contributions}

In this paper, we resolve this sub-optimality for both the spiked Wigner model and the spiked rectangular model by introducing a prior-free, polynomial-time test statistic. Our framework combines the LSS of the first-score transformed matrix with a direct entrywise sum of the second-score transformed matrix. By optimally balancing these spectral and entrywise components, under mild assumptions on the prior, our hypothesis tests achieve the exact information-theoretic fundamental limits of the Neyman--Pearson likelihood ratio tests in polynomial time—requiring only standard linear algebra operations like log-determinants and traces—without requiring any prior knowledge of the spike distributions.

For spiked Wigner matrices, the proposed test statistic is given by
   \beq \begin{split} \label{eq:Wigner_stat}
        \mathcal{S}_\SNR^{\mathrm{Wig}}(f_\SNR^*, c_\SNR^*) &:= \sum_{i=1}^{N} f_\SNR^* (\wt\mu_i) + \frac{c_\SNR^*}{\sqrt{N}} \sum_{1 \le i < j \le N} \hM_{ij} - N\int_{-2}^2 \frac{\sqrt{4-z^2}}{2\pi} f_\SNR^*(z)\,\dd z \\
	\hM_{ij} &:= \frac{1}{\sqrt{N}}\,\frac{p''(\sqrt{N}M_{ij})}{p(\sqrt{N}M_{ij})},
   \end{split} \eeq
where $\wt\mu_i$'s are the eigenvalues of $\tM$. (See Theorem \ref{thm:Wigner_S_CLT} and Corollary \ref{cor:Wigner_optimal_test} for the definition of $f_\SNR^*$ and $c_\SNR^*$.) We propose an algorithm (Algorithm \ref{alg:Wigner_optimal_test}) for the hypothesis test based on the test statistic in \eqref{eq:Wigner_stat}, where we reject $\bsH_0$ if and only if $\mathcal{S}_\SNR^{\mathrm{Wig}} > \frac{1}{2}\big(\E[\mathcal{S}_\SNR^{\mathrm{Wig}} | \bsH_0] + \E[\mathcal{S}_\SNR^{\mathrm{Wig}} | \bsH_1]\big)$. The sum of the Type-I and Type-II errors of the proposed test converges to the theoretical limit obtained in \cite{ChungLeeLee2025,ChooHanLee2026}, which is $\erfc\big(\sqrt{\rho_L^{\mathrm{Wig}}}/2 \big)$, where $\erfc$ is the complementary error function and we define
    \begin{equation} \label{eq:intro_rho_Wigner}
        \rho_L^{\mathrm{Wig}} := -\frac{1}{4}\log(1 - \SNR F_p) + \frac{1}{4}\left(\frac{2F_d}{w_2} - F_p\right)\SNR + \frac{1}{16}\left(G_p - 2F_p^2\right)\SNR^2,
    \end{equation}
where
    \begin{equation} \label{eq:intro_Gp}
        F_d := \int_{-\infty}^\infty \frac{(p_d'(w))^2}{p_d(w)}\,\dd w, \quad G_p := \int_{-\infty}^{\infty} \frac{(p''(w))^2}{p(w)}\,\dd w.
    \end{equation}
Here, $w_2 = \Var{(\sqrt{N}W_{ii})}$, $F_d$ is the Fisher information of the diagonal entries and $G_p$ is the second-order information constant. Evaluating the test statistic (via Cholesky decomposition) takes $O(N^3)$ time.

For spiked rectangular matrices, we also propose a test statistic analogous to \eqref{eq:Wigner_stat} and an algorithm (Algorithm \ref{alg:rect_optimal_test}) for the hypothesis test based on it. We find that the total error of the proposed test for the spiked rectangular model converges to the theoretical limit obtained in \cite{ChooLee2026}. The test statistic can be obtained in $O(\min(K, N)^3 + KN\min(K,N))$ time.

Furthermore, we also quantify the exact asymptotic performance gap between
the proposed joint tests and the optimal first-score transformed
LSS tests in both models (Theorem~\ref{thm:diff_error}).
We show that this gap vanishes precisely when $p$ is Gaussian
or proportional to $\sech^\alpha(b_\alpha x)$ for some $\alpha>0$
(Corollary~\ref{cor:LSS_optimal_density}).

To check the performance of the proposed tests, we conduct numerical experiments for both the spiked Wigner model and the spiked rectangular model. We find that the total error from the proposed test nearly matches the theoretical limit, and clearly outperforms the LSS-only test.

\subsection{Related Works}

The study of spiked random matrix models was initiated by Johnstone \cite{Johnstone2001} for sample covariance matrices and extended to symmetric matrices via the spiked Wigner model \cite{Peche2006,FeralPeche2007}. A central phenomenon in these models is the Baik--Ben Arous--P\'ech\'e (BBP) phase transition \cite{BBP2005}: when the SNR exceeds a certain threshold, the largest eigenvalue detaches from the bulk, enabling consistent detection via PCA \cite{BaiYao2008,BenaychGeorgesNadakuditi2011,KnowlesYin2013}. Below this threshold, extreme eigenvalues carry no asymptotic information about the spike \cite{BaikSilverstein2006,LeeSchnelli2016}. For non-Gaussian noise with Fisher information $F_p > 1$, Perry et al.\ \cite{Perry2018} showed that applying the entrywise first-score transformation  lowers the strong detection thresholds.

In the subcritical regime for the spiked Wigner model, consistent detection is impossible. Under Gaussian noise, exploiting the connection to the Sherrington--Kirkpatrick spin glass model \cite{AizenmanLebowitzRuelle,BaikLee2016}, El Alaoui, Krzakala, and Jordan \cite{AlaouiJordan2020} established the asymptotic normality of the log-likelihood ratio (LLR) and the minimal total error. Algorithmically,  Chung and Lee \cite{ChungLee2019,ChungLee2022} and Johnstone and Onatski \cite{JohnstoneOnatski2020} showed that under Gaussian noise, an optimal linear spectral statistic (LSS) test achieves this exact LR limit. Furthermore, Moitra and Wein \cite{MoitraWein2025} analyzed the precise error rates of low-degree polynomial algorithms in the Gaussian spiked Wigner model, showing that computationally efficient tests match the optimal LR error rate whenever the prior satisfies the sub-Gaussian second-moment condition. For non-Gaussian noise and sub-Gaussian priors, Chung, Lee, and Lee \cite{ChungLeeLee2025} and Choo, Han, and Lee \cite{ChooHanLee2026} proved that the LLR converges to a universal Gaussian law.

A parallel development holds for the spiked rectangular model in the subcritical regime. For Gaussian matrices, Onatski, Moreira, and Hallin \cite{OnatskiMoreiraHallin2013,OnatskiMoreiraHallin2014} established the asymptotic normality of the LLR and showed that a logarithmic LSS of the sample covariance matrix achieves the optimal error limit (see also \cite{MontanariReichmanZeitouni2015,Perry2018}). For non-Gaussian noise, Jung, Chung, and Lee \cite{JungChungLee2021} derived the optimal LSS test for both the untransformed and entrywise transformed matrices in the subcritical regime, and showed that pre-transformation extends the detection threshold. Recently, Choo and Lee \cite{ChooLee2026} proved the universal asymptotic normality of the LLR for general non-Gaussian noise and sub-Gaussian priors, establishing the theoretical limit for the weak detection.

\subsection{Organization of the Paper}

The rest of the paper is organized as follows. In Section \ref{sec:main}, we introduce our main results on the spiked Wigner models and the spiked rectangular models. In Section \ref{sec:idea}, we provide the heuristics and ideas of our main results and the proofs for them. In Section \ref{sec:experiment}, we illustrate our results by numerical experiments. We conclude the paper in Section \ref{sec:conclusion} with the summary of our results and future research directions.
Details of the algorithms and the proofs of the main results can be found in Appendix.

\section{Main Results} \label{sec:main}

In this section, we state our main results on the optimal statistic that uses both the first-score transformed matrix and the second-score transformed matrix. Throughout the paper, we assume the following for the data matrix:

\begin{assump}[Spiked model] \label{assump:model} \label{assump:Wigner} \label{assump:rect}
Consider the real symmetric spiked Wigner matrix $M = \sqrt{\lambda}\,\bsx\bsx^T + W \in \R^{N \times N}$ and the real spiked rectangular matrix $Y = \sqrt{\lambda}\,\bsu\bsv^T + X \in \R^{K \times N}$.
\begin{enumerate}
    \item \emph{(Dimensions and Delocalized Spikes)} In the rectangular model, as $N \to \infty$, the dimension $K = K(N)$ satisfies $d := K/N \to d_0 \in (0, \infty)$ with $|d - d_0| = O(N^{-1})$. The spike vectors $\bsx \in \R^N$, $\bsu \in \R^K$, and $\bsv \in \R^N$ satisfy $\|\bsx\|_2 = \|\bsu\|_2 = \|\bsv\|_2 = 1$ and the delocalization bounds $\|\bsx\|_\infty \le N^{-\phi}$, $\|\bsu\|_\infty \le K^{-\phi}$, and $\|\bsv\|_\infty \le N^{-\phi}$ for some constant $\phi > 3/8$.
    \item \emph{(Noise Regularity)} The normalized entries $\sqrt{N}W_{ij}$ ($i < j$) and $\sqrt{N}X_{ij}$ are i.i.d.\ with a smooth, positive, symmetric density $p(w)$ on $\R$ having mean $0$, variance $1$, and finite moments of all orders. In the Wigner model, the normalized diagonal entries $\sqrt{N/w_2}\,W_{ii}$ ($w_2 > 0$) are i.i.d.\ with a smooth, positive, symmetric density $p_d(w)$ having mean $0$, variance $1$, and finite moments of all orders.
    \item \emph{(Polynomial Growth of Score Functions)} The score functions
    \[
        h^{(1)}(w) := -\frac{p'(w)}{p(w)}, \qquad h_d^{(1)}(w) := -\frac{p_d'(w)}{p_d(w)}, \qquad h^{(2)}(w) := \frac{p''(w)}{p(w)}
    \]
    and all of their derivatives are polynomially bounded: for each integer $s \ge 0$, there exists $C_s > 0$ such that $|(h^{(1)})^{(s)}(w)| + |(h_d^{(1)})^{(s)}(w)| + |(h^{(2)})^{(s)}(w)| \le C_s(1 + |w|^{C_s})$.
\end{enumerate}
\end{assump}

Let $Z$ be a random variable with density $p$.
In addition to the constants defined in
\eqref{eq:intro_Fisher} and \eqref{eq:intro_Gp},
we define
\[
 H_p := \frac{1}{2F_p}
 \E\left[h^{(1)}(Z)^2 h^{(2)}(Z)\right],
 \qquad
 \widetilde w_4 :=
 \frac{1}{F_p^2}\E\left[h^{(1)}(Z)^4\right].
\]
Note that $\widetilde w_4>1$, since
$h^{(1)}(Z)^2$ is non-constant.

\subsection{Results on the Spiked Wigner Model} \label{subsec:spiked_Wigner_main}

Our first main result is the asymptotic normality of the test statistic for the spiked Wigner model. Given the observed $N \times N$ matrix $M$, we define the entrywise first-score transformed matrix $\tM = (\tM_{ij})_{1 \le i,j \le N}$ and the off-diagonal second-score matrix $\hM = (\hM_{ij})_{1 \le i < j \le N}$ by
\begin{equation} 
\begin{aligned}
    \tM_{ij} &:= \frac{1}{\sqrt{F_p N}}\,h^{(1)}\big(\sqrt{N}M_{ij}\big) \quad (i \neq j), &
    \tM_{ii} &:= \sqrt{\frac{w_2}{F_d N}}\,h_d^{(1)}\left(\sqrt{\frac{N}{w_2}} M_{ii}\right), \\
    \hM_{ij} &:= \frac{1}{\sqrt{N}}\,h^{(2)}\big(\sqrt{N}M_{ij}\big) \quad (1 \le i < j \le N).
\end{aligned}
\end{equation}

\begin{thm}[Optimal Wigner Test Statistic] \label{thm:Wigner_S_CLT}
Suppose Assumption \ref{assump:model} holds and let $\SNR \in (0, 1/F_p)$. Set
\[
	f_\SNR^*(x) := -\frac{1}{2}\log\big(1 - \sqrt{\SNR F_p}\,x + \SNR F_p\big) + \sqrt{\SNR}\left(\frac{\sqrt{F_d}}{w_2} - \frac{\sqrt{F_p}}{2}\right)x - \frac{\SNR F_p}{4} x^2, \qquad c_\SNR^* := \frac{\SNR}{2},
\]
and the semicircle-centered joint test statistic
\begin{equation} \label{eq:S_Wig_def_thm}
    \mathcal{S}_\SNR^{\mathrm{Wig}} := \sum_{i=1}^{N} f_\SNR^*(\wt\mu_i) + \frac{c_\SNR^*}{\sqrt{N}} \sum_{1 \le i < j \le N} \hM_{ij} - N\int_{-2}^{2} \frac{\sqrt{4-z^2}}{2\pi}\,f_\SNR^*(z)\,\dd z.
\end{equation}
Recall the definition of $\rho_L^{\mathrm{Wig}}$ in \eqref{eq:intro_rho_Wigner}. Then, as $N \to \infty$, $\mathcal{S}_\SNR^{\mathrm{Wig}}$ converges in distribution to a Gaussian random variable under both $\bsH_0$ ($\lambda = 0$) and $\bsH_1$ ($\lambda = \SNR$):
\begin{equation} \label{eq:S_Wig_Gaussian_conv}
    \mathcal{S}_\SNR^{\mathrm{Wig}} \Rightarrow \begin{cases}
        \caN\big(m_0^{\mathrm{Wig}}(\SNR),\, 2\rho_L^{\mathrm{Wig}}\big) & \text{under } \bsH_0, \\[4pt]
        \caN\big(m_1^{\mathrm{Wig}}(\SNR),\, 2\rho_L^{\mathrm{Wig}}\big) & \text{under } \bsH_1,
    \end{cases}
\end{equation}
where the limiting means and variance are given explicitly by
\begin{align}
	m_0^{\mathrm{Wig}}(\SNR) &:= -\frac{1}{4}\log(1 - \SNR F_p) - \frac{1}{4}\SNR F_p + \frac{\wt{w}_4 - 3}{8}\SNR^2 F_p^2,  \label{eq:S_Wig_m0} \\[4pt]
    m_1^{\mathrm{Wig}}(\SNR) &:= m_0^{\mathrm{Wig}}(\SNR) + 2\rho_L^{\mathrm{Wig}}. \nonumber
\end{align}

\end{thm}

See Section \ref{sec:idea} for the rationale behind the use of the test statistic in Theorem \ref{thm:Wigner_S_CLT}. In our test, we compare the test statistic with the average of the means $m_0^{\mathrm{Wig}}(\SNR)$ and $m_1^{\mathrm{Wig}}(\SNR)$, which can be computed from the known parameters and the data matrix in polynomial time. We remark that the test statistic can be evaluated via the log-determinant and the traces of the transformed matrix, instead of computing the eigenvalues $\wt \mu_i$. The exact detail of our test is in Algorithm \ref{alg:Wigner_optimal_test} in Appendix \ref{app:algorithm}. The error of the test matches the theoretical limit as follows:

\begin{cor}[Optimal Wigner Test Error] \label{cor:Wigner_optimal_test}
Under the assumptions of Theorem \ref{thm:Wigner_S_CLT}, the sum of the Type-I and Type-II errors of the hypothesis test defined in Algorithm \ref{alg:Wigner_optimal_test} converges to $\erfc (\sqrt{\rho_L^{\mathrm{Wig}}}/2 )$ as $N \to \infty$.
\end{cor}

\subsection{Results on the Spiked Rectangular Model} \label{subsec:spiked_rect_main}

Our second main result is the asymptotic normality of the test statistic for the spiked rectangular model. Given the observed $K\times N$ matrix $Y$, we define the entrywise first-score transformed matrix $\tY = (\tY_{ij})_{1 \le i \le K, 1 \le j \le N}$ and the second-score matrix $\hY = (\hY_{ij})_{1 \le i \le K, 1 \le j \le N}$ by
\begin{equation}\label{eq:tY_hY_def}
 \tY_{ij}=\frac{h^{(1)}(\sqrt N Y_{ij})}{\sqrt{NF_p}},
 \qquad
 \hY_{ij}=\frac{h^{(2)}(\sqrt N Y_{ij})}{\sqrt N},
 \qquad 1\le i\le K,\quad 1\le j\le N .
\end{equation}
Let $d_- := (1 - \sqrt{d_0})^2$ and $d_+ := (1 + \sqrt{d_0})^2$ denote the spectral edges of the Marchenko--Pastur distribution $\mu_{\mathrm{MP},d_0}$ with aspect ratio $d_0$:
\begin{equation}
    \dd\mu_{\mathrm{MP},d_0}(y)
    = \frac{\sqrt{(y-d_-)(d_+-y)}}{2\pi d_0 y}
    \mathbf{1}_{[d_-,d_+]}(y)\,\dd y
    + \big(1-d_0^{-1}\big)_+ \delta_0(\dd y).
\end{equation}
We denote by $\mu_{\mathrm{MP},d}$ the corresponding
distribution with $d_0$ replaced by $d=K/N$.

\begin{thm}[Optimal Rectangular Test Statistic] \label{thm:rect_S_CLT}
Suppose Assumption \ref{assump:model} holds and let $\SNR \in (0, \sqrt{d_0}/F_p)$. Set
\[
	f_\SNR^*(y) = -\frac{1}{2}\log\left(1 - \frac{\SNR F_p}{d_0}(y - 1 - d_0) + \frac{\SNR^2 F_p^2}{d_0}\right) - \frac{\SNR F_p}{2d_0}(y - 1 - d_0),
\]
and the Marchenko--Pastur-centered joint test statistic
\begin{equation} \label{eq:S_rect_def_thm}
    \mathcal{S}_\SNR^{\mathrm{rect}} := \sum_{i=1}^{K} f_\SNR^*(\wt\mu_i) + \frac{\SNR}{2 d_0 \sqrt{N}} \sum_{i=1}^{K} \sum_{j=1}^{N} \hY_{ij} - K\int f_\SNR^* (z) \, \dd\mu_{\mathrm{MP},d} (z),
\end{equation}
where $\wt\mu_1 \ge \wt\mu_2 \ge \dots \ge \wt\mu_K \ge 0$ are the eigenvalues of $\tS = \tY\tY^T$. Then, as $K, N \to \infty$ with $K/N \to d_0 \in (0, \infty)$, $\mathcal{S}_\SNR^{\mathrm{rect}}$ converges in distribution to a Gaussian random variable under both $\bsH_0$ ($\lambda = 0$) and $\bsH_1$ ($\lambda = \SNR$):
\begin{equation} \label{eq:S_rect_Gaussian_conv}
    \mathcal{S}_\SNR^{\mathrm{rect}} \Rightarrow \begin{cases}
        \caN\big(m_0^{\mathrm{rect}}(\SNR),\, 2\rho_L^{\mathrm{rect}}\big) & \text{under } \bsH_0, \\[4pt]
        \caN\big(m_1^{\mathrm{rect}}(\SNR),\, 2\rho_L^{\mathrm{rect}}\big) & \text{under } \bsH_1,
    \end{cases}
\end{equation}
where the limiting means and variance are given explicitly by
\begin{align}
		m_0^{\mathrm{rect}}(\SNR) &:= -\frac{1}{4}\log\left(1 - \frac{\SNR^2 F_p^2}{d_0}\right) + \frac{\wt{w}_4 - 3}{4}\cdot\frac{\SNR^2 F_p^2}{d_0}, \label{eq:S_rect_m0} \\
    m_1^{\mathrm{rect}}(\SNR) &:= m_0^{\mathrm{rect}}(\SNR) + 2\rho_L^{\mathrm{rect}}, \nonumber \\
    \rho_L^{\mathrm{rect}} &:= -\frac{1}{4} \log\left(1 - \frac{\SNR^2 F_p^2}{d_0}\right) + \frac{\SNR^2}{8 d_0}\left(G_p - 2F_p^2\right). \label{eq:S_rect_var}
\end{align}

\end{thm}

Our test for the spiked rectangular model is analogous to that for the spiked Wigner model; see Algorithm \ref{alg:rect_optimal_test} in Appendix \ref{app:algorithm} for more detail. Again, the error of the test matches the theoretical limit, $\erfc (\sqrt{\rho_L^{\mathrm{rect}}}/2 )$, proved in \cite{ChooLee2026}, as follows:

\begin{cor}[Optimal Rectangular Test Error] \label{cor:rect_optimal_test}
Under the assumptions of Theorem \ref{thm:rect_S_CLT}, the sum of the Type-I and Type-II errors of the hypothesis test defined in Algorithm \ref{alg:rect_optimal_test} converges to $\erfc (\sqrt{\rho_L^{\mathrm{rect}}}/2 )$ as $N \to \infty$.
\end{cor}

\subsection{Comparison with Purely Spectral Tests}\label{subsec:comparison_pure_LSS}

For each model, we compare the joint test with the optimal test
based only on an LSS after the first-score transformation. This comparison
quantifies the gain from including the entrywise sum of the second score.
The following theorem shows that the difference between the corresponding
error parameters is proportional to the same noise-dependent quantity
\(\Delta_p\) in both models, and determines when the joint test has
strictly smaller limiting total error.
\begin{thm}[Exact loss of using purely spectral LSS]\label{thm:diff_error}
	Let \(Z\) be a random variable with density \(p\) as in
Assumption~\ref{assump:model}.
	The quantity $\Delta_p:=G_p-4H_p^2/(\widetilde w_4-1)$ satisfies
	\begin{align*}
 	\Delta_p
		&=\inf_{a,b\in\mathbb R}\E\!\left[(h^{(2)}(Z)-a h^{(1)}(Z)^2-b)^2\right]\\
		&=\E\!\left[\left(h^{(2)}(Z)-\frac{2H_p}{F_p(\widetilde w_4-1)}(h^{(1)}(Z)^2-F_p)\right)^2\right]\geq 0 .
\end{align*}
Let 
\[ \rho_{\mathrm{LSS}}^{\mathrm{Wig}} = -\frac{1}{4}\log(1-\SNR F_p)+\frac{1}{4}\left(\frac{2F_d}{w_2}-F_p \right)\SNR + \frac{1}{8}\left( \frac{2H_p^2}{\wt w_4 -1}-F_p^2 \right)\SNR^2,\]
and
\[ \rho_{\mathrm{LSS}}^{\mathrm{rect}} = -\frac{1}{4}\log\left(1-\frac{\SNR^2 F_p^2}{d_0}\right)+\frac{\SNR^2}{4d_0}\left( \frac{2H_p^2}{\wt w_4 -1}-F_p^2 \right),\]
the $\rho$ of optimal purely spectral LSS tests based on analytic test function applied to the first-score transformed matrix for each models.
Then
\[
 \rho_L^{\mathrm{Wig}}-\rho_{\mathrm{LSS}}^{\mathrm{Wig}}
    =\frac{\omega^2}{16}\Delta_p,\qquad
 \rho_L^{\mathrm{rect}}-\rho_{\mathrm{LSS}}^{\mathrm{rect}}
    =\frac{\omega^2}{8d_0}\Delta_p .
\]
For $*\in\{\mathrm{Wig},\mathrm{rect}\}$, the purely spectral LSS test has limiting total error
\(\erfc(\sqrt{\rho_{\mathrm{LSS}}^*}/2)\).
It equals the LR limit $\erfc(\sqrt{\rho_L^*}/2)$ precisely when
\(\Delta_p=0\), and exceeds it when \(\Delta_p>0\).
\end{thm}

We prove Theorem \ref{thm:diff_error} in Appendix \ref{sec:diff_error_proof}. Using the condition $\Delta_p=0$ in Theorem \ref{thm:diff_error}, we can classify all noise densities satisfying the Assumption~\ref{assump:model} for which the optimal first-score transformed LSS test using the density is optimal.
\begin{cor}\label{cor:LSS_optimal_density}
	Let \(p\) denote the density of the standardized noise entries
\(\sqrt{N}\,W_{ij}\) for \(i<j\) in the Wigner model or
\(\sqrt{N}\,X_{ij}\) in the rectangular model, as in
Assumption~\ref{assump:model}. Then the purely spectral LSS test is optimal if and only if $p$ is the standard Gaussian density or
	\[ p(x)=p_\alpha(x)=\frac{b_\alpha}{B(1/2,\alpha/2)}\sech^\alpha(b_\alpha x),\qquad b_\alpha=\sqrt{\psi_1(\alpha/2) /2},\qquad \alpha>0.\]
	Here $B$ denotes the beta function and
\(\psi_1(t)=(\log\Gamma)''(t)=\sum_{k=0}^{\infty}(t+k)^{-2}\)
is the trigamma function.
\end{cor}
We prove Corollary \ref{cor:LSS_optimal_density} in Appendix \ref{sec:diff_error_proof}.

\section{Heuristics and Proof Strategy} \label{sec:idea}

In this section, we explain the heuristic idea about our test statistic and the proof strategy for our main result. For simplicity, we mainly focus on the spiked Wigner model.

\subsection{Heuristics}

The information-theoretic limit of the weak detection can be understood by investigating the log-likelihood ratio $\log \mathcal{L}^{\mathrm{Wig}}(\SNR)$. The behavior of $\log\mathcal{L}^{\mathrm{Wig}}(\SNR)$ can be analyzed via multigraph expansion technique \cite{ChooHanLee2026}, and its fluctuation is asymptotically Gaussian. More precisely, it was proved in \cite{ChooHanLee2026} that
\begin{equation} \label{eq:intro_LLR_Wigner}
        \log \mathcal{L}^{\mathrm{Wig}}(\SNR) \Rightarrow \begin{cases}
            \caN(-\rho_L^{\mathrm{Wig}},\, 2\rho_L^{\mathrm{Wig}}) & \text{under } \bsH_0, \\
            \caN(\rho_L^{\mathrm{Wig}},\, 2\rho_L^{\mathrm{Wig}}) & \text{under } \bsH_1.
        \end{cases}
\end{equation}

Recall the definition of $\rho_L^{\mathrm{Wig}}$ in \eqref{eq:intro_rho_Wigner}. If we use the pure LSS of the first-score transformed matrix for the test, after optimization, the error rate is governed by a different parameter in which the second-order information constant $G_p$ in \eqref{eq:intro_rho_Wigner} is replaced by the smaller quantity
\[
    G_p - \Delta_p = \frac{4H_p^2}{\wt{w}_4 - 1} \le G_p.
\]
(See \cite{ChungLee2019}.) The root cause of this information loss is structural: the second-order trace mode of the first-score transformed matrix, namely $\Tr(\tM^2)$, is a sum of squares of the first score $(h^{(1)})^2 = (p'/p)^2$. When expanded to order $\SNR^2$ in the SNR, $(h^{(1)})^2$ acts as an imperfect, noisy proxy for the true second-order score function
\begin{equation} \label{eq:intro_second_score}
    h^{(2)}(w) := \frac{p''(w)}{p(w)}.
\end{equation}

In our test statistic, we choose the function $f_\SNR^*$ so that the quadratic spectral mode in the first-score transformed matrix is eliminated. Instead, we add the entrywise sum of the second-score transformed matrix to match the contribution from the true second-order score function. (In the framework of the multigraph expansion, it corresponds to the contribution from the double edges of the multigraphs.) After optimizing the ratio between the contributions from the first-score and the second-score matrices in the combined statistic, we find that our test achieves the exact LR test limit.

\subsection{Ideas of Proofs}

To prove Theorem \ref{thm:Wigner_S_CLT} and Corollary \ref{cor:Wigner_optimal_test}, we use the following 2-step strategy.

\emph{Step 1:}  Joint CLT for LSS and entrywise second-score sum in the Wigner model

In the first step, we prove that our test statistic is asymptotically normal. In the following theorem, we state a more general result, which asserts that any linear combination of the LSS and the entrywise second-score sum is asymptotically Gaussian. Note that, for any function $f$ analytic on an open interval containing $[-2, 2]$, its Chebyshev coefficients are defined by
\begin{equation} \label{eq:Wigner_Cheb}
    \tau_\ell(f) := \frac{1}{\pi} \int_{-2}^2 T_\ell\left(\frac{x}{2}\right) \frac{f(x)}{\sqrt{4-x^2}}\,\dd x \qquad (\ell = 0, 1, 2, \dots),
\end{equation}
where $T_\ell(\cos\theta) = \cos(\ell\theta)$ is the $\ell$-th Chebyshev polynomial of the first kind.

	\begin{thm}[Joint CLT for the Spiked Wigner Model]\label{thm:Wigner_joint_CLT}
Suppose Assumption~\ref{assump:Wigner} holds, and let \(\mu_{\mathrm{sc}}\) denote the semicircle law on \([-2,2]\).
Fix \(0\le\lambda<1/F_p\), a real-valued function \(f\) analytic on a
neighborhood of \([-2,2]\), and \(c\in\mathbb R\). Define
\[
 S_N^{\mathrm{Wig}}(f,c)
 =\Tr f(\tM)+\frac c{\sqrt N}\sum_{i<j}\hM_{ij}.
\]
As \(N\to\infty\),
\begin{equation}\label{eq:Wigner_joint_CLT_conv}
 S_N^{\mathrm{Wig}}(f,c)-N\int f\,\dd\mu_{\mathrm{sc}}
 \ \Rightarrow\ \mathcal N\big(m_{\mathrm{Wig}}(f,c,\lambda),
                               V_{\mathrm{Wig}}(f,c)\big).
\end{equation}
The null mean and the shift
\(\Delta m_{\mathrm{Wig}}(f,c,\lambda)
 :=m_{\mathrm{Wig}}(f,c,\lambda)-m_{\mathrm{Wig}}(f,c,0)\) are given by
\begin{align}
 m_{\mathrm{Wig}}(f,c,0)
 &=\frac{f(2)+f(-2)}4-\frac{\tau_0(f)}2
   +(w_2-2)\tau_2(f)+(\widetilde w_4-3)\tau_4(f),\label{eq:Wigner_null_mean}\\
 \Delta m_{\mathrm{Wig}}(f,c,\lambda)
 &=\sqrt{\lambda F_d}\,\tau_1(f)+\lambda H_p\tau_2(f)
   +\frac{c\lambda G_p}4+\sum_{\ell\ge3}(\lambda F_p)^{\ell/2}\tau_\ell(f).
 \label{eq:Wigner_mean_shift}
\end{align}
The limiting variance is
\begin{equation}\label{eq:V_Wig_fc}
 \begin{aligned}
 V_{\mathrm{Wig}}(f,c)&=V_{\tM}(f)+4cH_p\tau_2(f)+\frac{c^2}{2}G_p,\\
 V_{\tM}(f)&=w_2\tau_1(f)^2+2(\widetilde w_4-1)\tau_2(f)^2
             +2\sum_{\ell\ge3}\ell\,\tau_\ell(f)^2 .
 \end{aligned}
\end{equation}
\end{thm}

To prove Theorem~\ref{thm:Wigner_joint_CLT}, we project the second score onto the first score and its square at each off-diagonal entry. The projected term can be absorbed into the spectral test function. We then prove asymptotic independence between the spectral term and the residual term. Finally, we conclude the proof with joint central limit theorem. The full proof is given in Appendix~\ref{subsec:Wigner_proofs}.

\emph{Step 2:} Optimizing the asymptotic signal-to-noise ratio

With the asymptotic normality obtained in Step 1, it is natural to find an optimal function $f$ and an optimal weight $c$ in Theorem \ref{thm:Wigner_joint_CLT}. More precisely, we want to maximize the following quantity, which we call the asymptotic signal-to-noise ratio
\begin{equation} \label{eq:Wigner_SNR_objective}
    \mathrm{SNR}_{\mathrm{Wig}}(f, c; \SNR) := \frac{|\Delta m_{\mathrm{Wig}}(f, c, \SNR)|}{\sqrt{V_{\mathrm{Wig}}(f, c)}}.
\end{equation}

The following theorem provides the optimal choice of $f$ and $c$.

\begin{thm}[Optimal Function and Weight for the Spiked Wigner Model] \label{thm:Wigner_optimal}
Suppose Assumption \ref{assump:Wigner} holds, $\SNR \in (0, 1/F_p)$, and $\Delta_p>0$. Then for any function $f$ analytic on an open neighborhood of $[-2, 2]$ and any $c \in \R$ (not both trivial),
\begin{equation} \begin{split} \label{eq:Wigner_SNR_bound}
    \frac{|\Delta m_{\mathrm{Wig}}(f, c, \SNR)|}{\sqrt{V_{\mathrm{Wig}}(f, c)}} &\le \frac{|\Delta m_{\mathrm{Wig}}(f_\SNR^*, c_\SNR^*, \SNR)|}{\sqrt{V_{\mathrm{Wig}}(f_\SNR^*, c_\SNR^*)}} \\
&= \sqrt{ -\frac{1}{2}\log(1 - \SNR F_p) + \left(\frac{F_d}{w_2} - \frac{F_p}{2}\right)\SNR + \left(\frac{G_p}{8} - \frac{F_p^2}{4}\right)\SNR^2 },
\end{split} \end{equation}
where the optimal function $f_\SNR^*$ and optimal constant $c_\SNR^*$ are given by
\begin{equation} \label{eq:Wigner_optimal_f_c_explicit}
\begin{aligned}
	f_\SNR^*(x) &:= -\frac{1}{2}\log(1 - \sqrt{\SNR F_p}\,x + \SNR F_p) + \sqrt{\SNR}\left(\frac{\sqrt{F_d}}{w_2} - \frac{\sqrt{F_p}}{2}\right)x - \frac{\SNR F_p}{4} x^2, \\
    c_\SNR^* &:= \frac{\SNR}{2}.
\end{aligned}
\end{equation}
Equality holds in \eqref{eq:Wigner_SNR_bound} if and only if $(f(x), c) = \big(C_1 f_\SNR^*(x) + C_2,\, C_1 c_\SNR^*\big)$ for some constants $C_1 \neq 0$ and $C_2 \in \R$.
\end{thm}

We prove Theorem~\ref{thm:Wigner_optimal} in Appendix~\ref{subsec:Wigner_optimization} by decomposing the fluctuation into Chebyshev modes, as in \cite{ChungLee2019,ChungLee2022}.

Now, Theorem \ref{thm:Wigner_S_CLT} and Corollary \ref{cor:Wigner_optimal_test} easily follow from Theorem \ref{thm:Wigner_joint_CLT} with the choice of the function and the weight in Theorem \ref{thm:Wigner_optimal}.

The rectangular counterparts, Theorem~\ref{thm:rect_S_CLT} and Corollary~\ref{cor:rect_optimal_test}, follow from the joint central limit theorem and the optimization in Theorems~\ref{thm:step2_joint_CLT} and~\ref{thm:step3_optimal}.

\section{Numerical Experiments} \label{sec:experiment}

In this section, we conduct numerical simulations.

\subsection{Numerical experiments for spiked Wigner matrices} \label{subsec:numerical_Wigner}

We consider $N \times N$ data matrices of dimension $N = 256$ generated under the null hypothesis $\bsH_0: M = W$ ($\lambda = 0$) and under the alternative hypothesis $\bsH_1: M = W + \sqrt{\SNR} \bsx \bsx^T$ with $\SNR = 0.5$.
The normalized entries $\sqrt{N} W_{ij}$ ($1 \leq i \leq j \leq N$) of the Wigner noise matrix $W$ are drawn i.i.d.\ from the two component Gaussian scale mixture, a standard model for non-Gaussian noise,
\beq \label{eq:gsm_density}
p(x) = p_d(x) = 0.1\phi_s(x)+0.9\phi_{5s}(x), \qquad x \in \R,
\eeq
where $\phi_t(x)$ is a density of Gaussian random variable $\mathcal{N}(0, t^2)$ and $s=22.6^{-1 /2}\approx 0.2104$ so that $p$ and $p_d$ have mean $0$ and variance $1$.
That is, $90\%$ of the entries are drawn from $\mathcal{N}(0, 25s^2)$ and $10\%$ of the entries are drawn from $\mathcal{N}(0, s^2)$.
All the conditions in Assumption \ref{assump:model} hold.
Numerical integration yields the parameters in Theorem \ref{thm:Wigner_S_CLT}:
\[
    F_p = F_d \approx 1.3172, \quad G_p \approx 12.513, \quad H_p \approx 0.7573, \quad w_2 = 1, \quad \wt{w}_4 \approx 1.7248, \quad \frac{4H_p^2}{\wt{w}_4 - 1} \approx 3.165.
\]
The spectral detection threshold is $1/F_p \approx 0.7592$, so $\SNR = 0.5$ lies in the subcritical regime ($\SNR F_p \approx 0.6586 < 1$). 
Recall the definition of $\rho_L^{\mathrm{Wig}}$ in \eqref{eq:intro_rho_Wigner}. The theoretical limiting sum of Type-I and Type-II errors in \cite{ChooHanLee2026} is
\[
	\err_{\text{theory}}(\SNR) = \erfc\left(\sqrt{\rho_L^{\mathrm{Wig}}}/2 \right) \approx 0.5919.
\]

\begin{table}[t]
\centering
\caption{Empirical hypothesis testing errors across $5,000$ independent samples of $256 \times 256$ matrices under $\bsH_0$ ($\lambda = 0$) and $\bsH_1$ ($\lambda = \SNR = 0.5$) with Gaussian scale mixture noise \eqref{eq:gsm_density}.}
\label{tab:sim_results}
\vspace{0.2cm}
\begin{tabular}{lccc}
\toprule
\textbf{Statistic / Prior} & \textbf{Type-I Error} & \textbf{Type-II Error} & \textbf{Total Error} \\
\midrule
\multicolumn{4}{l}{\emph{Joint LSS} (Theorem~\ref{thm:Wigner_S_CLT}, Algorithm~\ref{alg:Wigner_optimal_test})} \\
\quad Theoretical limit & $0.2960$ & $0.2960$ & $0.5919$ \\
\quad Rademacher prior & $0.2918$ & $0.2908$ & $0.5826$ \\
\quad Spherical prior & $0.2914$ & $0.3148$ & $0.6062$ \\
\quad Uniform prior & $0.2988$ & $0.3004$ & $0.5992$ \\
\midrule
\multicolumn{4}{l}{\emph{Pre-transformed LSS}} \\
\quad Theoretical limit & $0.3217$ & $0.3217$ & $0.6434$ \\
\midrule
Exact LLR (Spherical) & $0.2974$ & $0.3052$ & $0.6026$ \\
\bottomrule
\end{tabular}
\end{table}

To test prior universality, we evaluate three strictly sub-Gaussian spike priors under $\bsH_1$: (i) the Rademacher prior $\sqrt{N} x_i \sim \mathrm{Unif}\{-1, +1\}$, (ii) the spherical prior $\bsx / \|\bsx\| \sim \mathrm{Unif}(\mathbb{S}^{N-1})$, and (iii) the uniform prior $\sqrt{N} x_i \sim \mathrm{Unif}[-\sqrt{3}, \sqrt{3}]$. For the spherical prior, we also compute the exact Bayes log-likelihood ratio $\log \caL(\SNR)$ via Monte Carlo integration on $\mathbb{S}^{N-1}$.

For each setting, we generate $5,000$ independent samples of $M$ under $\bsH_0$ and $5,000$ independent samples under $\bsH_1$.
Table \ref{tab:sim_results} reports the empirical testing errors.
The empirical total errors for the Rademacher ($0.5826$), spherical ($0.6062$ for Joint LSS and $0.6026$ for the exact LLR), and uniform ($0.5992$) priors agree closely with the theoretical prediction $0.5919$ and confirm that the limiting behavior under $\bsH_1$ is independent of the signal prior. (The uniform prior is not normalized, but we nevertheless include it in the experiment for the comparison.)
For the Gaussian scale mixture in \eqref{eq:gsm_density}, the computed moments give
$\Delta_p=G_p-4H_p^2/(\widetilde w_4-1)\approx 12.513-3.165=9.348$.
Thus the purely spectral test of \cite{ChungLee2019} incurs a positive loss for this noise density. Theorem~\ref{thm:diff_error} gives
$\rho_L^{\mathrm{Wig}}-\rho_{\mathrm{LSS}}^{\mathrm{Wig}}
=\SNR^2\Delta_p/16\approx 0.1461$.
Using the limiting total error formula $\erfc(\sqrt{\rho}/2)$,
we obtain a reduction of $0.0515$ in limiting total error,
from $0.6434$ for the pre-transformed LSS test to $0.5919$ for
the joint LSS test (Table~\ref{tab:sim_results}).

\begin{figure}[t]
	\centering
	\includegraphics[width=0.8\textwidth]{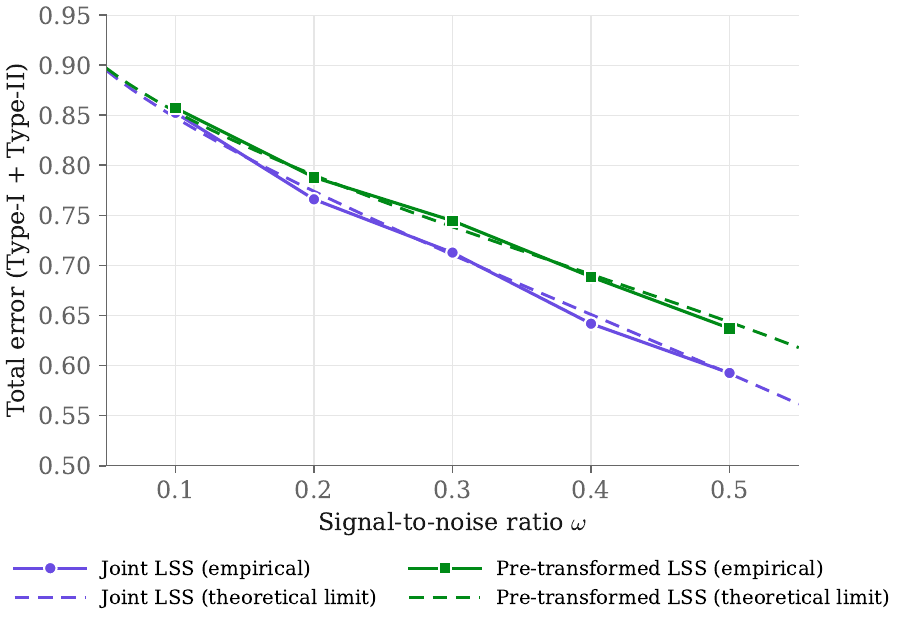}
	\caption{The empirical error from the proposed test (solid) and the theoretical limit (dashed). }
	\label{fig:Wigner_test}
\end{figure}

In the second experiment, we compare the empirical hypothesis testing errors and the theoretical limits. We again generate $5,000$ independent samples of $M$ under $\bsH_0$ and $\bsH_1$, respectively, under the same setting above with Rademacher prior and varying the SNR from $0.1$ to $0.5$. 
In Figure \ref{fig:Wigner_test}, we can see that the error from the proposed test closely matches the theoretical error.

\subsection{Numerical experiments for spiked rectangular matrices} \label{subsec:numerical_rect}

We next perform numerical experiments for the $K \times N$ rank-one spiked rectangular matrix model
\[
    Y = X + \sqrt{\lambda}\,\bsu\bsv^T,
\]
to test between the null hypothesis $\bsH_0: \lambda = 0$ and the alternative hypothesis $\bsH_1: \lambda = \SNR = 0.5$.
We fix $K = 256$ and vary $N \in \{96, 128, 160, 192, 224, 256\}$ to examine how the effective signal changes with the aspect ratio $d_0$ at fixed $\SNR$.
As in the spiked Wigner experiment, the rescaled noise entries $\sqrt{N} X_{ij}$ ($1 \leq i \leq K$, $1 \leq j \leq N$) are drawn i.i.d.\ from the Gaussian scale mixture \eqref{eq:gsm_density} with $F_p \approx 1.3172$ and $G_p \approx 12.513$, and the signal vectors $\bsu \in \R^K$ and $\bsv \in \R^N$ are drawn independently from the Rademacher prior, $\sqrt{K} u_i \stackrel{\text{i.i.d.}}{\sim} \mathrm{Unif}\{-1,+1\}$ and $\sqrt{N} v_j \stackrel{\text{i.i.d.}}{\sim} \mathrm{Unif}\{-1,+1\}$.

\begin{figure}[t]
    \centering
    \includegraphics[width=0.8\textwidth]{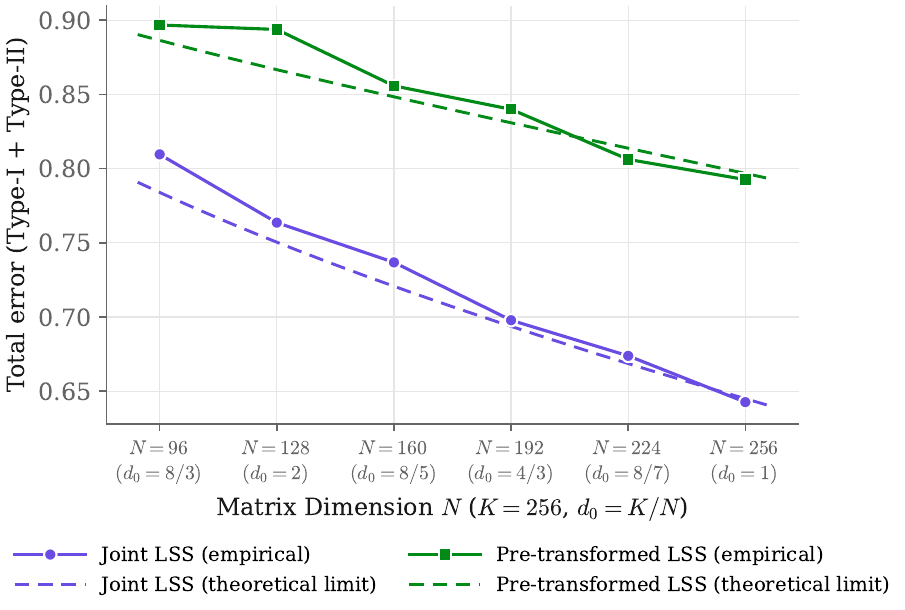}
    \caption{Empirical total errors (solid) and theoretical limits (dashed) for the joint LSS test and the pre-transformed LSS test.}
    \label{fig:rect_test}
\end{figure}

We generate $5,000$ independent samples of the matrix $Y$ under $\bsH_0$ and $5,000$ independent samples under $\bsH_1$ with $\SNR = 0.5$ for each aspect ratio. We compute the joint LSS test and the pre-transformed LSS test for each sample. In Figure \ref{fig:rect_test}, we can see that the empirical errors of both tests closely match their theoretical limits.

For the Gaussian scale mixture in \eqref{eq:gsm_density},
$\Delta_p=G_p-4H_p^2/(\widetilde w_4-1)\approx 9.35$.
At $\SNR=0.5$, Theorem~\ref{thm:diff_error} therefore gives
\[
    \rho_L^{\mathrm{rect}}-\rho_{\mathrm{LSS}}^{\mathrm{rect}}
    = \frac{\SNR^2\Delta_p}{8d_0}
    \approx \frac{0.2921}{d_0}.
\]
Using \eqref{eq:S_rect_var} and the limiting total error formula
$\erfc(\sqrt{\rho}/2)$, we obtain a reduction in limiting total error
from $0.8864$ to $0.7839$ at $d_0=8/3$ ($N=96$) and
from $0.7968$ to $0.6449$ at $d_0=1$ ($N=256$)
when passing from the pre-transformed LSS test to the joint LSS test.

\section{Conclusion and Future Works} \label{sec:conclusion}

In this paper, we investigated the weak detection problem for both spiked Wigner matrices and spiked rectangular matrices under non-Gaussian noise in the subcritical regime. By introducing a unified framework that combines the linear spectral statistics of the first-score transformed matrix with the entrywise sum of the second-score transformed matrix, we successfully closed the sub-optimality gap inherent in purely spectral methods. We proved that the resulting hypothesis tests achieve the exact information-theoretic fundamental limits of the optimal Neyman--Pearson likelihood ratio tests. Crucially, our proposed test statistics are prior-free and computable in polynomial time, relying solely on efficient linear algebra operations such as log-determinants and trace evaluations.

There are several promising directions for future research. An immediate generalization is to extend this joint spectral-entrywise framework to multi-spike models or general low-rank perturbations. It would also be of significant interest to investigate whether similar joint statistics can achieve fundamental information limits in correlated noise structures or generalized tensor models. Finally, exploring the algorithmic connection between these optimal statistical thresholds and computationally efficient machine learning paradigms, such as low-degree polynomials or approximate message passing algorithms, remains an important avenue for bridging statistical optimality and computational tractability.

\subsection*{Acknowledgement}
Ji Oon Lee is grateful to the Department of Mathematics, Harvard University, for their kind hospitality during a visit in the academic year 2026-2027, where part of this work was completed. This work was partially supported by National Research Foundation of Korea under grant number RS-2023-NR076695.

\begin{appendix}

\section{Algorithms} \label{app:algorithm}

In this appendix, we precisely state our proposed test for the optimal weak detection. In Algorithm \ref{alg:Wigner_optimal_test}, we state the pseudocode for the test for spiked Wigner model.

\begin{algorithm}[htbp]
\caption{Optimal Joint Spectral-Entrywise Hypothesis Test for the Spiked Wigner Model}
\label{alg:Wigner_optimal_test}
\begin{algorithmic}[1]
\REQUIRE Observed $N \times N$ symmetric matrix $M = (M_{ij})$; target SNR $\SNR \in (0, 1/F_p)$; off-diagonal and diagonal noise densities $p, p_d$ and diagonal variance parameter $w_2 > 0$.
\ENSURE Decision between $\bsH_0: \lambda = 0$ and $\bsH_1: \lambda = \SNR$.

\STATE \textbf{Precompute score functions and channel constants:}
\[
    h^{(1)}(w) = -\frac{p'(w)}{p(w)}, \qquad h_d^{(1)}(w) = -\frac{p_d'(w)}{p_d(w)}, \qquad h^{(2)}(w) = \frac{p''(w)}{p(w)},
\]
\[ \begin{split}
    F_p &= \int_{-\infty}^{\infty} \frac{(p'(w))^2}{p(w)}\,\dd w, \quad
    F_d = \int_{-\infty}^{\infty} \frac{(p_d'(w))^2}{p_d(w)}\,\dd w, \quad \\
    G_p &= \int_{-\infty}^{\infty} \frac{(p''(w))^2}{p(w)}\,\dd w, \quad
    \wt{w}_4 = \frac{1}{F_p^2}\int_{-\infty}^{\infty} \frac{(p'(w))^4}{(p(w))^3}\,\dd w.
\end{split} \]

\STATE \textbf{Construct the entrywise transformed matrices $\tM$ and $\hM$:}
\FOR{$1 \le i \le j \le N$}
    \IF{$i < j$}
        \STATE $\tM_{ij} \leftarrow \frac{1}{\sqrt{F_p N}}\,h^{(1)}\big(\sqrt{N}M_{ij}\big)$, \quad $\tM_{ji} \leftarrow \tM_{ij}$
        \STATE $\hM_{ij} \leftarrow \frac{1}{\sqrt{N}}\,h^{(2)}\big(\sqrt{N}M_{ij}\big)$
    \ELSE
        \STATE $\tM_{ii} \leftarrow \sqrt{\frac{w_2}{F_d N}}\,h_d^{(1)}\left(\sqrt{\frac{N}{w_2}}\,M_{ii}\right)$
    \ENDIF
\ENDFOR

\STATE \textbf{Evaluate the optimal joint test statistic $\mathcal{S}_\SNR^{\mathrm{Wig}}$ via log-determinant and traces:}
Compute $\log\det\big((1 + \SNR F_p)I_N - \sqrt{\SNR F_p}\,\tM\big)$ (e.g., via Cholesky or LU decomposition) and evaluate:
\[ \begin{split}
    \mathcal{S}_\SNR^{\mathrm{Wig}} &\leftarrow -\frac{1}{2}\log\det\Big((1 + \SNR F_p)I_N - \sqrt{\SNR F_p}\,\tM\Big) + \sqrt{\SNR}\left(\frac{\sqrt{F_d}}{w_2} - \frac{\sqrt{F_p}}{2}\right)\Tr(\tM) - \frac{\SNR F_p}{4}\Tr(\tM^2) \\
& \qquad + \frac{\SNR}{2\sqrt{N}} \sum_{1 \le i < j \le N} \hM_{ij} + \frac{N\SNR F_p}{2}.
\end{split} \]

\STATE \textbf{Compute the critical threshold $\tau_\SNR^{\mathrm{Wig}}$:}
\[
   m_0^{\mathrm{Wig}}(\SNR) \leftarrow -\frac{1}{4}\log(1 - \SNR F_p) - \frac{1}{4}\SNR F_p + \frac{\wt{w}_4 - 3}{8}\SNR^2 F_p^2,
\]
\[
    \rho_L^{\mathrm{Wig}} \leftarrow -\frac{1}{4}\log(1 - \SNR F_p) + \frac{1}{4}\left(\frac{2F_d}{w_2} - F_p\right)\SNR + \frac{1}{16}\left(G_p - 2F_p^2\right)\SNR^2,
\]
\[
    \tau_\SNR^{\mathrm{Wig}} \leftarrow m_0^{\mathrm{Wig}}(\SNR) + \rho_L^{\mathrm{Wig}}.
\]

\STATE \textbf{Decision rule:}
\IF{$\mathcal{S}_\SNR^{\mathrm{Wig}} > \tau_\SNR^{\mathrm{Wig}}$}
    \RETURN Reject $\bsH_0$ (declare $\bsH_1: \lambda = \SNR$).
\ELSE
    \RETURN Fail to reject $\bsH_0$ (declare $\bsH_0: \lambda = 0$).
\ENDIF
\end{algorithmic}
\end{algorithm}

In Algorithm \ref{alg:rect_optimal_test}, we state the pseudocode for the test for spiked rectangular model.

\begin{algorithm}[htbp]
\caption{Optimal Joint Spectral-Entrywise Hypothesis Test for the Spiked Rectangular Model}
\label{alg:rect_optimal_test}
\begin{algorithmic}[1]
\REQUIRE Observed $K \times N$ rectangular matrix $Y = (Y_{ij})$ with aspect ratio $d_0 = K/N$; target SNR $\SNR \in (0, \sqrt{d_0}/F_p)$; noise density $p$.
\ENSURE Decision between $\bsH_0: \lambda = 0$ and $\bsH_1: \lambda = \SNR$.

\STATE \textbf{Precompute score functions and channel constants:}
\[
    h^{(1)}(w) = -\frac{p'(w)}{p(w)}, \qquad h^{(2)}(w) = \frac{p''(w)}{p(w)},
\]
\[
    F_p = \int_{-\infty}^{\infty} \frac{(p'(w))^2}{p(w)}\,\dd w, \qquad
    G_p = \int_{-\infty}^{\infty} \frac{(p''(w))^2}{p(w)}\,\dd w, \qquad
    \wt{w}_4 = \frac{1}{F_p^2}\int_{-\infty}^{\infty} \frac{(p'(w))^4}{(p(w))^3}\,\dd w.
\]

\STATE \textbf{Construct the entrywise transformed matrices $\tY$ and $\hY$:}
\FOR{$1 \le i \le K$ \textbf{and} $1 \le j \le N$}
    \STATE $\tY_{ij} \leftarrow \frac{1}{\sqrt{F_p N}}\,h^{(1)}\big(\sqrt{N}Y_{ij}\big)$
    \STATE $\hY_{ij} \leftarrow \frac{1}{\sqrt{N}}\,h^{(2)}\big(\sqrt{N}Y_{ij}\big)$
\ENDFOR

\STATE \textbf{Evaluate the optimal joint test statistic $\mathcal{S}_\SNR^{\mathrm{rect}}$ via log-determinant and traces:}
Form the $K \times K$ sample covariance matrix $\tS \leftarrow \tY\tY^T$, compute $\log\det\Big(\big(1 + \frac{\SNR F_p (1 + d_0) + \SNR^2 F_p^2}{d_0}\big)I_K - \frac{\SNR F_p}{d_0}\tS\Big)$ (e.g., via Cholesky or LU decomposition), and set $c_\SNR^* = \frac{\SNR}{2 d_0}$ to evaluate (noting that $-K\int f_\SNR^*(z)\,\dd\mu_{\mathrm{MP}}(z) = -\frac{K-N}{2}\big(\SNR F_p - \log(1 + \SNR F_p)\big)$):
\[ \begin{split}
	\mathcal{S}_\SNR^{\mathrm{rect}} &\leftarrow -\frac{1}{2}\log\det\left(I_K - \frac{\SNR F_p}{d_0}\big(\tS - (1+d_0)I_K\big) + \frac{\SNR^2 F_p^2}{d_0}I_K\right) - \frac{\SNR F_p}{2d_0}\Big(\Tr(\tS) - K(1+d_0)\Big) \\
    & \qquad + \frac{c_\SNR^*}{\sqrt{N}} \sum_{i=1}^{K} \sum_{j=1}^{N} \hY_{ij} - \frac{K-N}{2}\Big(\SNR F_p - \log(1 + \SNR F_p)\Big).
\end{split} \]

\STATE \textbf{Compute the critical threshold $\tau_\SNR^{\mathrm{rect}}$:}
\[
    m_0^{\mathrm{rect}}(\SNR) \leftarrow -\frac{1}{4}\log\left(1 - \frac{\SNR^2 F_p^2}{d_0}\right) + \frac{\wt{w}_4 - 3}{4}\cdot\frac{\SNR^2 F_p^2}{d_0},
\]
\[
    \rho_L^{\mathrm{rect}} \leftarrow -\frac{1}{4}\log\left(1 - \frac{\SNR^2 F_p^2}{d_0}\right) + \frac{\SNR^2}{8d_0}\left(G_p - 2F_p^2\right),
\]
\[
    \tau_\SNR^{\mathrm{rect}} \leftarrow m_0^{\mathrm{rect}}(\SNR) + \rho_L^{\mathrm{rect}}.
\]

\STATE \textbf{Decision rule:}
\IF{$\mathcal{S}_\SNR^{\mathrm{rect}} > \tau_\SNR^{\mathrm{rect}}$}
    \RETURN Reject $\bsH_0$ (declare $\bsH_1: \lambda = \SNR$).
\ELSE
    \RETURN Fail to reject $\bsH_0$ (declare $\bsH_0: \lambda = 0$).
\ENDIF
\end{algorithmic}
\end{algorithm}

\section{Proof for Spiked Wigner Model} \label{sec:Wigner_setup}

In this appendix, we prove our results on the spiked Wigner models. 

Recall the definition of the entrywise first-score transformed matrix and the off-diagonal second-score matrix,
\begin{equation} \label{eq:tM_hM_def}
\begin{aligned}
    \tM_{ij} &:= \frac{1}{\sqrt{F_p N}}\,h^{(1)}\big(\sqrt{N}M_{ij}\big) \quad (i \neq j), &
    \tM_{ii} &:= \sqrt{\frac{w_2}{F_d N}}\,h_d^{(1)}\left(\sqrt{\frac{N}{w_2}} M_{ii}\right), \\
    \hM_{ij} &:= \frac{1}{\sqrt{N}}\,h^{(2)}\big(\sqrt{N}M_{ij}\big) \quad (1 \le i < j \le N).
\end{aligned}
\end{equation}
We also recall the fundamental score moment constants under $\bsH_0$ ($\lambda = 0$):
\begin{equation} \label{eq:Wigner_constants}
\begin{aligned}
    F_p &= \int_{-\infty}^{\infty} \frac{(p'(w))^2}{p(w)}\,\dd w, &
    F_d &= \int_{-\infty}^{\infty} \frac{(p_d'(w))^2}{p_d(w)}\,\dd w, &
    G_p &= \int_{-\infty}^{\infty} \frac{(p''(w))^2}{p(w)}\,\dd w, \\
    H_p &= \frac{1}{2F_p}\int_{-\infty}^{\infty} \frac{(p'(w))^2 p''(w)}{(p(w))^2}\,\dd w, &
    \wt{w}_4 &= \frac{1}{F_p^2}\int_{-\infty}^{\infty} \frac{(p'(w))^4}{(p(w))^3}\,\dd w.
\end{aligned}
\end{equation}
(Note that $H_p$ was denoted by $G^H$ in \cite{ChungLee2022}; we use $H_p$ throughout this manuscript so that $G_p = \int \frac{(p'')^2}{p}\,\dd w$ matches the notation of \cite{ChooHanLee2026} and \cite{ChooLee2026}.)

Recall that the Chebyshev coefficients of a function $f$, analytic on an open interval containing $[-2, 2]$, are defined by
\begin{equation}
    \tau_\ell(f) := \frac{1}{\pi} \int_{-2}^2 T_\ell\left(\frac{x}{2}\right) \frac{f(x)}{\sqrt{4-x^2}}\,\dd x \qquad (\ell = 0, 1, 2, \dots),
\end{equation}
where $T_\ell(\cos\theta) = \cos(\ell\theta)$ is the $\ell$-th Chebyshev polynomial of the first kind.

\subsection{Joint Central Limit Theorem for Spiked Wigner Matrices}
\label{subsec:Wigner_proofs}

Let $\wt\mu_1 \ge \wt\mu_2 \ge \dots \ge \wt\mu_N$ denote the eigenvalues of $\tM$. We first establish the joint central limit theorem for the linear spectral statistic of $\tM$ and the entrywise sum of $\hM_{ij}$. In the remainder of the appendix, we use the subscript $0$ to denote conditioning on $\lambda = 0$. For example, $\E_0 [ \cdot ] := \E [\cdot | \lambda = 0]$; the variance and the covariance $\Var_0$ and $\Cov_0$ are defined analogously.

\begin{proof}[Proof of Theorem~\ref{thm:Wigner_joint_CLT}]
Fix the spike \(\boldsymbol x\) and \(0\le\lambda<1/F_p\), and take expectations
under this model unless indicated otherwise. Write
\[
 S_N^{\mathrm{Wig}}(f,c)=\Tr f(\tM)+cY_N,\qquad
 Y_N=\frac1{\sqrt N}\sum_{i<j}\hM_{ij}.
\]
Both terms use the same noise entries. We first extract from \(Y_N\) the part
that contributes to the fluctuation of \(\Tr(\tM^2)\). We can then absorb that
part into \(f\) and compare the remaining sum with an independent copy.

Fix \(i<j\) and, for this entry, write
\[
 X=\sqrt N\,\tM_{ij}=\frac{h^{(1)}(Z_{ij}+\delta_{ij})}{\sqrt{F_p}},
 \qquad Y=\sqrt N\,\hM_{ij}=h^{(2)}(Z_{ij}+\delta_{ij}),
 \qquad \delta_{ij}=\sqrt{\lambda N}\,x_ix_j ,
\]
where \(Z_{ij}=\sqrt N W_{ij}\) has density \(p\). We now orthogonally project \(Y\) in \(L^2\) onto the subspace spanned by \(1, X,\) and \(X^2\).
Writing \(a_{ij}\) and \(b_{ij}\) for the corresponding
projection coefficients, we obtain
\begin{equation}\label{eq:Wigner_projection_orth}
 \begin{aligned}
 r_{ij}&{}:=Y-\E Y-a_{ij}(X-\E X)-b_{ij}(X^2-\E X^2),\\
 \E r_{ij}&=\E[r_{ij}X]=\E[r_{ij}X^2]=0 .
 \end{aligned}
\end{equation}
Solving the orthogonality conditions in
\eqref{eq:Wigner_projection_orth} for \(a_{ij}\) and \(b_{ij}\)
gives
\[
 \binom{a_{ij}}{b_{ij}}
 =
 \begin{pmatrix}
  \Var(X) & \Cov(X,X^2) \\
  \Cov(X,X^2) & \Var(X^2)
 \end{pmatrix}^{-1}
 \binom{\Cov(X,Y)}{\Cov(X^2,Y)}.
\]
We now verify that the covariance matrix is invertible for
all sufficiently large \(N\) and estimate the projection
coefficients uniformly in \(i<j\).
At \(\lambda=0\), \(X\) is odd and \(Y\) is even as functions of \(Z_{ij}\).
Hence \(\Cov_0(X,Y)=\Cov_0(X,X^2)=0\), while
\[
 \Var_0 X=1,\qquad \Var_0(X^2)=\widetilde w_4-1,\qquad
 \Cov_0(X^2,Y)=\frac{\E[(h^{(1)}(Z_{ij}))^2h^{(2)}(Z_{ij})]}{F_p}=2H_p .
\]
Here \(\widetilde w_4-1>0\) since \(h^{(1)}\) is continuous, vanishes at
zero, and has positive second moment under the positive density \(p\).
Under the alternative, \(\max_{i<j}|\delta_{ij}|\le\sqrt{\lambda N}\,
\|\boldsymbol x\|_\infty^2=o(1)\). The polynomial derivative bounds give
\(\|h^{(k)}(Z_{ij}+\delta_{ij})-h^{(k)}(Z_{ij})\|_{L^q}
\le C_q|\delta_{ij}|\) for \(k=1,2\) and fixed \(q\). Thus the covariances
differ from their null values by \(O(|\delta_{ij}|)\), uniformly in the entry.
Since~\(\widetilde w_4-1>0\), the covariance matrix is
uniformly invertible for all sufficiently large \(N\).
Substituting these estimates into the expression for the
projection coefficients yields
\[
 \begin{aligned}
 \binom{a_{ij}}{b_{ij}}
 &=
 \left(
 \begin{pmatrix}
  1 & 0 \\
  0 & \widetilde w_4-1
 \end{pmatrix}
 +O(|\delta_{ij}|)
 \right)^{-1}
 \left(
 \binom{0}{2H_p}+O(|\delta_{ij}|)
 \right)\\
 &=
 \begin{pmatrix} 0 \\[2pt] \dfrac{2H_p}{\widetilde w_4-1} \end{pmatrix}
 +O(|\delta_{ij}|).
 \end{aligned}
\]
Since \(\Var_0Y=G_p\),
orthogonality also gives
\[
 \E r_{ij}^2=\Var Y-a_{ij}\Cov(X,Y)-b_{ij}\Cov(X^2,Y)
 =G_p-\frac{4H_p^2}{\widetilde w_4-1}+o(1)
\]
uniformly. The residuals have bounded moments of every fixed order.

Divide the first identity in \eqref{eq:Wigner_projection_orth} by \(N\) and sum over \(i<j\).
Replacing the coefficients by their limits costs \(o_{L^2}(1)\), since the
errors are centered and independent across entries and their total variance is
at most \(CN^{-2}\sum_{i<j}\delta_{ij}^2=O(N^{-1})\). Each off-diagonal
square occurs twice in \(\Tr(\tM^2)\), and the diagonal sum has variance
at most \(\sum_i\E\tM_{ii}^4=O(N^{-1})\). It follows that
\[
 Y_N-\E Y_N=\frac{H_p}{\widetilde w_4-1}
 \big(\Tr(\tM^2)-\E\Tr(\tM^2)\big)+\frac1N\sum_{i<j}r_{ij}+o_{L^2}(1).
\]
Set \(a=cH_p/(\widetilde w_4-1)\) and \(g(t)=f(t)+at^2\). Adding
\(c\E_\lambda Y_N\) to the projected sum restores the entrywise term in
\(S_N^{\mathrm{Wig}}(f,c)\). Since \(\int t^2\,\dd\mu_{\mathrm{sc}}(t)=1\),
we have \(N\int g\,\dd\mu_{\mathrm{sc}}=N\int f\,\dd\mu_{\mathrm{sc}}+aN\).
Consequently,
\begin{equation}\label{eq:Wigner_projection_trace}
 \begin{aligned}
 &S_N^{\mathrm{Wig}}(f,c)-N\int f\,\dd\mu_{\mathrm{sc}}\\
 &\quad=\Tr g(\tM)-N\int g\,\dd\mu_{\mathrm{sc}}
         +\frac cN\sum_{i<j}r_{ij}
         +c\E_\lambda Y_N-a\big(\E_\lambda\Tr(\tM^2)-N\big)+o_P(1).
 \end{aligned}
\end{equation}

We next show that the centered trace and the residual sum in \eqref{eq:Wigner_projection_trace} are asymptotically independent. To do so, we compare their joint characteristic function with the product of their marginal characteristic functions by replacing the residuals one at a time with independent copies. Let \(r'_{ij}\) be copies of the respective \(r_{ij}\), mutually independent
and independent of all original noise entries. We replace the residuals one at a time in lexicographic order. Immediately before replacing \(r_{ij}\), the residual sum in \eqref{eq:Wigner_projection_trace} is
\[
 \begin{aligned}
    \quad &\frac1N\left(\sum_{(a,b)<(i,j)}r'_{ab}
        +r_{ij}+\sum_{(a,b)>(i,j)}r_{ab}\right).
 \end{aligned}
\]
Replacing \(r_{ij}\) by its independent copy \(r'_{ij}\) adds \((r'_{ij}-r_{ij})/N\) to the residual sum. Throughout these replacements, we compute the trace using the original matrix \(\widetilde M\). Condition on the original noise entries and copies at all other positions, and denote
the remaining expectation by \(\E_{ij}\). The two outer sums now contribute
the same phase factor, whose absolute value is one. To isolate the dependence on
\(X=\sqrt N\,\tM_{ij}\), set \( (i, j) \)- and \( (j, i) \)-entries to zero to obtain \(\tM^{(ij)}\).
As the entry varies, eigenvalues can leave the neighborhood of
\([-2,2]\) on which \(g\) is analytic. To bound the Taylor remainder uniformly
in the entry, choose \(g_*\in C_c^\infty(\R)\) by multiplying \(g\) by
a smooth cutoff supported in this neighborhood and equal to one near
\([-2,2]\), then extending by zero. Since $\| \widetilde M \| - 2 = o_P(1)$ and \(g-g_*\) vanishes identically on an open neighborhood
of \([-2,2]\), we find that \(\Tr(g-g_*)(\tM)=o_P(1)\).
For fixed real \(u,v\), put
\[
 U=\frac{E_{ij}+E_{ji}}{\sqrt N},\qquad
 F(t)=\exp\!\left(iu\Tr g_*(\tM^{(ij)}+tU)\right).
\]
Then \(F(X)=e^{iu\Tr g_*(\tM)}\) throughout the replacement. After removing the common phase,
the conditional difference is \(\E_{ij}[F(X)(e^{iv r_{ij}/N}-e^{iv r'_{ij}/N})]\).

First expand each residual exponential. For either \(z=r_{ij}\) or
\(z=r'_{ij}\), Taylor's formula gives
\[
 e^{ivz/N}=1+\frac{ivz}{N}-\frac{v^2z^2}{2N^2}+\varepsilon_N(z),
 \qquad |\varepsilon_N(z)|\le\frac{|v|^3|z|^3}{6N^3}.
\]
The constant terms cancel. Since \(|F(X)|=1\) and the third moments are
uniformly bounded, subtracting the expansions gives
\[
 \begin{aligned}
 &\E_{ij}\!\left[F(X)(e^{iv r_{ij}/N}-e^{iv r'_{ij}/N})\right]\\
 &\quad=\frac{iv}{N}\E_{ij}[(r_{ij}-r'_{ij})F(X)]
  -\frac{v^2}{2N^2}\E_{ij}[(r_{ij}^2-(r'_{ij})^2)F(X)]+O_v(N^{-3}).
 \end{aligned}
\]
Now expand the spectral factor \(F(X)\) in these two terms. In the first,
the projection in \eqref{eq:Wigner_projection_orth} gives \(\E[r_{ij}X^k]=0\) for \(k=0,1,2\).
The corresponding moments of the copy vanish by independence, since
\(\E_{ij}[r'_{ij}X^k]=\E r'_{ij}\,\E X^k=0\).
Since \(F(0),F'(0),F''(0)\) are fixed under \(\E_{ij}\), multiplying the Taylor
expansion by \(r_{ij}-r'_{ij}\) leaves only the remainder in expectation.
\[
 \begin{aligned}
 F(X)&=F(0)+XF'(0)+\tfrac12 X^2F''(0)
       +\frac{X^3}{2}\int_0^1(1-s)^2 F'''(sX)\,\dd s,\\
 \E_{ij}[(r_{ij}-r'_{ij})F(X)]
 &=\E_{ij}\!\left[(r_{ij}-r'_{ij})\frac{X^3}{2}
              \int_0^1(1-s)^2 F'''(sX)\,\dd s\right].
 \end{aligned}
\]
In the term with prefactor \(N^{-2}\), only the constant needs to be removed.
The two residuals have the same second moment, so
\[
 \begin{aligned}
 \E_{ij}[(r_{ij}^2-(r'_{ij})^2)F(X)]
 &=\E_{ij}[(r_{ij}^2-(r'_{ij})^2)(F(X)-F(0))]\\
 &=\E_{ij}\!\left[(r_{ij}^2-(r'_{ij})^2)X\int_0^1 F'(sX)\,\dd s\right].
 \end{aligned}
\]

Each derivative in \(t\) contributes a factor of \(N^{-1/2}\).
Indeed, differentiating the Fourier representation of \(g_*(\tM^{(ij)}+tU)\)
inserts one \(U\) per derivative between unitary factors by Duhamel's formula.
Estimating one \(U\) in trace norm and the others in operator norm gives
\[
 \left|\frac{\dd^k}{\dd t^k}\Tr g_*(\tM^{(ij)}+tU)\right|
 \le C\|U\|_1\|U\|_{\mathrm{op}}^{k-1}
           \int_{\mathbb R}|s|^k|\widehat{g_*}(s)|\,\dd s
 \le C_{g_*} N^{-k/2},\qquad k=1,2,3 .
\]
The chain rule gives \(\|F^{(k)}\|_\infty\le C_{g_*,u}N^{-k/2}\). Applying this
to the two integral remainders and using the uniform moments yields
\[
 \begin{aligned}
 \frac1N\left|\E_{ij}[(r_{ij}-r'_{ij})F(X)]\right|
 &\le \frac{C}{N^{5/2}}\E_{ij}[|r_{ij}-r'_{ij}|\,|X|^3],\\
 \frac1{N^2}\left|\E_{ij}[(r_{ij}^2-(r'_{ij})^2)F(X)]\right|
 &\le \frac{C}{N^{5/2}}\E_{ij}[|r_{ij}^2-(r'_{ij})^2|\,|X|].
 \end{aligned}
\]
Both expectations are uniformly bounded. Each replacement costs
\(O(N^{-5/2})\), and the telescoping sum over all \(\binom N2\) pairs
costs \(O(N^{-1/2})\). At the end, the copied residuals are independent of
\(\tM\) and their sum has the original marginal law. In particular,
\[
 \E\!\left[e^{iu\Tr g_*(\tM)}e^{(iv/N)\sum_{i<j}r'_{ij}}\right]
 =\E e^{iu\Tr g_*(\tM)}\,\E e^{(iv/N)\sum_{i<j}r_{ij}}.
\]
We now replace \(g_*\) by \(g\) in the joint characteristic
function and in the product of the marginals. The residual exponential has
absolute value one, so its expectation has absolute value at most one.
Thus the error in either expression is bounded by the expectation on the left below. For every
\(\varepsilon>0\),
\[
 \begin{aligned}
 &\E\left|e^{iu\Tr g(\tM)}-e^{iu\Tr g_*(\tM)}\right|\\
 &\qquad\le \varepsilon
   +2\Pee\!\left(|u|\,\big|\Tr g(\tM)-\Tr g_*(\tM)\big|>\varepsilon\right).
 \end{aligned}
\]
Indeed, when \(|u|\,|\Tr g(\tM)-\Tr g_*(\tM)|\le\varepsilon\), the two
exponentials differ by at most \(\varepsilon\), since
\(|e^{ix}-e^{iy}|\le |x-y|\) for real \(x,y\). On the complementary
event they differ by at most \(2\). Since \(\Tr g(\tM)-\Tr g_*(\tM)\to 0\)
in probability, the probability on the right tends to zero for each fixed
\(u\) and \(\varepsilon>0\). Taking \(N\to\infty\) and then
\(\varepsilon\downarrow0\) gives an \(o(1)\) error. Multiplying by the deterministic phase
\(\exp(-iuN\int g\,\dd\mu_{\mathrm{sc}})\) gives
\begin{equation}\label{eq:Wigner_projection_ind}
 \begin{aligned}
 &\E\!\left[e^{iu(\Tr g(\tM)-N\int g\,\dd\mu_{\mathrm{sc}})}
                 e^{(iv/N)\sum_{i<j}r_{ij}}\right]\\
 &\qquad=\E e^{iu(\Tr g(\tM)-N\int g\,\dd\mu_{\mathrm{sc}})}
          \,\E e^{(iv/N)\sum_{i<j}r_{ij}}+o(1).
 \end{aligned}
\end{equation}

We can now read the limit from the two factors in \eqref{eq:Wigner_projection_ind}. By~\cite[Theorem~3]{ChungLee2022},
the first factor converges to the characteristic function of
\(\mathcal N(m_{\mathrm{Wig}}(g,0,\lambda),V_{\tM}(g))\), with the scalar
mean given by~\cite[Eq.~(29)]{ChungLee2022}.
The residuals are independent across \(i<j\), so
\[
 \Var\!\left(\frac1N\sum_{i<j}r_{ij}\right)
 \longrightarrow \frac12\left(G_p-\frac{4H_p^2}{\widetilde w_4-1}\right).
\]
If this limit is positive, Lyapunov's condition follows from
\(N^{-3}\sum_{i<j}\E|r_{ij}|^3=O(N^{-1})\). If it is zero, the sum tends to
zero in \(L^2\). Taking \(v=cu\) in \eqref{eq:Wigner_projection_ind} therefore gives a Gaussian
limit for the sum of the semicircle-centered trace and the residual term in
\eqref{eq:Wigner_projection_trace}. Its mean is \(m_{\mathrm{Wig}}(g,0,\lambda)\).

To express this variance in terms of \(f\), use
\((2\cos\theta)^2=2+2\cos(2\theta)\). Among the coefficients of positive degree,
only \(\tau_2\) changes, with \(\tau_2(g)-\tau_2(f)=cH_p/(\widetilde w_4-1)\).
The coefficient of \(\tau_2(f)^2\) in the scalar variance is
\(2(\widetilde w_4-1)\). The change in spectral variance and the contribution
from the residual sum therefore give
\[
 \begin{aligned}
 V_{\tM}(g)-V_{\tM}(f)
 &=2(\widetilde w_4-1)\big(\tau_2(g)^2-\tau_2(f)^2\big)
 =4cH_p\tau_2(f)+\frac{2c^2H_p^2}{\widetilde w_4-1},\\
 V_{\mathrm{Wig}}(f,c)
 &=V_{\tM}(g)+\frac{c^2}{2}\left(G_p-\frac{4H_p^2}{\widetilde w_4-1}\right)
 =V_{\tM}(f)+4cH_p\tau_2(f)+\frac{c^2}{2}G_p .
 \end{aligned}
\]

It remains to evaluate the deterministic terms in \eqref{eq:Wigner_projection_trace}. For
\(Z\) of density \(p\), both \(h^{(2)}\) and \((h^{(1)})^2\) are even.
For either function \(\psi\), symmetry and the polynomial derivative bounds give
\[
 \E\psi(Z+\delta)=\E\psi(Z)+\frac{\delta^2}{2}\E\psi''(Z)+O(\delta^4),
 \qquad |\delta|\le1 .
\]
Integrating twice by parts gives \(\E\psi''(Z)=\int\psi(z)p''(z)\,\dd z\).
Using the definitions of \(G_p,H_p\) and \(\E h^{(2)}(Z)=0\), we obtain
\[
 \E h^{(2)}(Z+\delta)=\tfrac12G_p\delta^2+O(\delta^4),\qquad
 \frac1{F_p}\E\big[h^{(1)}(Z+\delta)^2\big]=1+H_p\delta^2+O(\delta^4).
\]
Here \(N^{-1}\sum_{i<j}\delta_{ij}^2
=\frac{\lambda}{2}(1-\sum_i x_i^4)=\lambda/2+o(1)\) and
\(N^{-1}\sum_{i<j}\delta_{ij}^4=o(1)\) since \(\max_{i<j}\delta_{ij}^2=o(1)\).
Summing the expansions yields
\[
 \E_\lambda Y_N=\frac{\lambda G_p}{4}+o(1),\qquad
 2\sum_{i<j}\E_\lambda\tM_{ij}^2=N-1+\lambda H_p+o(1).
\]
On the diagonal, the normalized shifts \(\sqrt{\lambda N/w_2}\,x_i^2\)
are uniformly \(o(1)\). The same Taylor bound for the squared diagonal score
gives \(\sum_i\E_\lambda\tM_{ii}^2=w_2+O(\sum_i x_i^4)=w_2+o(1)\).
Thus \(\E_\lambda\Tr(\tM^2)-N=w_2-1+\lambda H_p+o(1)\).

For \(q(t)=t^2\), the scalar mean formula in~\cite[Eq.~(29)]{ChungLee2022} gives
\(m_{\mathrm{Wig}}(q,0,\lambda)=w_2-1+\lambda H_p\), since
\(\tau_0(q)=2\), \(\tau_2(q)=1\), and the other coefficients vanish.
By linearity of the scalar mean, the contribution \(a\,m_{\mathrm{Wig}}(q,0,\lambda)\)
from \(g=f+aq\) cancels the limit of \(a(\E_\lambda\Tr(\tM^2)-N)\) in
\eqref{eq:Wigner_projection_trace}. The resulting Gaussian mean is therefore
\[
 m_{\mathrm{Wig}}(f,0,\lambda)+\frac{c\lambda G_p}{4}.
\]
Inserting the scalar mean for \(f\) gives \eqref{eq:Wigner_null_mean} and
\eqref{eq:Wigner_mean_shift}, completing the proof.
\end{proof}

\subsection{Optimization of $(f,c)$ for the Spiked Wigner Model} \label{subsec:Wigner_optimization}
\begin{proof}[Proof of Theorem \ref{thm:Wigner_optimal}]
By Theorem \ref{thm:Wigner_joint_CLT}, the asymptotic mean shift $\Delta m_{\mathrm{Wig}}(f, c, \SNR)$ and the limiting variance $V_{\mathrm{Wig}}(f, c)$ are given by
\[
    \Delta m_{\mathrm{Wig}}(f, c, \SNR) = \sqrt{\SNR F_d}\,\tau_1(f) + \left( \SNR H_p \tau_2(f) + \frac{c\SNR}{4} G_p \right) + \sum_{\ell=3}^{\infty} (\SNR F_p)^{\ell/2} \tau_\ell(f)
\]
and
\[
    V_{\mathrm{Wig}}(f, c) = w_2 \tau_1(f)^2 + V_2\big(\tau_2(f), c\big) + 2\sum_{\ell=3}^{\infty} \ell \tau_\ell(f)^2,
\]
where the quadratic block variance is
\[
    V_2(\tau_2, c) := 2(\wt{w}_4 - 1)\tau_2^2 + 4c\,H_p\,\tau_2 + \frac{c^2}{2} G_p.
\]

Consider the two-dimensional subsystem in $v := \begin{pmatrix} \tau_2(f) \\ c \end{pmatrix}$. Its contribution to $\Delta m_{\mathrm{Wig}}(f, c, \SNR)$ is $b^T v$ and its contribution to $V_{\mathrm{Wig}}(f, c)$ is $v^T A v$, where
\[
    b := \begin{pmatrix} \SNR H_p \\ \frac{\SNR}{4} G_p \end{pmatrix}, \qquad A := \begin{pmatrix} 2(\wt{w}_4 - 1) & 2H_p \\ 2H_p & \frac{1}{2} G_p \end{pmatrix}.
\]
Under the condition $\det(A) = (\wt{w}_4 - 1)G_p - 4H_p^2 > 0$, the matrix $A$ is strictly positive definite. Crucially, the vector $b$ is an exact scalar multiple of the second column of $A$:
\begin{equation} \label{eq:Wigner_b_A_identity}
    b = \frac{\SNR}{2} \begin{pmatrix} 2H_p \\ \frac{1}{2} G_p \end{pmatrix} = A v^*, \qquad \text{where } v^* := \begin{pmatrix} 0 \\ \frac{\SNR}{2} \end{pmatrix}.
\end{equation}
Therefore, for any $v = \begin{pmatrix} \tau_2(f) \\ c \end{pmatrix} \in \R^2$, the Cauchy--Schwarz inequality with respect to the inner product $\langle u, v \rangle_A := u^T A v$ yields
\begin{equation} \label{eq:Wigner_CS_quadratic_block}
    (b^T v)^2 = \langle v^*, v \rangle_A^2 \le \langle v^*, v^* \rangle_A \langle v, v \rangle_A = \left( \frac{\SNR^2 G_p}{8} \right) V_2\big(\tau_2(f), c\big),
\end{equation}
with equality if and only if $v$ is a scalar multiple of $v^*$, i.e.,
\begin{equation} \label{eq:Wigner_tau2_c_cond}
    \tau_2(f) = 0, \qquad c = \frac{C_1 \SNR}{2}
\end{equation}
for some constant $C_1 \in \R$.

Next, applying the Cauchy--Schwarz inequality across all modes $\ell = 1$, $(\tau_2, c)$, and $\ell \ge 3$ gives
\[
\begin{aligned}
    \big(\Delta m_{\mathrm{Wig}}(f, c, \SNR)\big)^2 &= \left( \frac{\sqrt{\SNR F_d}}{\sqrt{w_2}} \cdot \sqrt{w_2}\tau_1(f) + b^T v + \sum_{\ell=3}^{\infty} \frac{(\SNR F_p)^{\ell/2}}{\sqrt{2\ell}} \cdot \sqrt{2\ell}\tau_\ell(f) \right)^2 \\
    &\le \left( \frac{\SNR F_d}{w_2} + \frac{\SNR^2 G_p}{8} + \sum_{\ell=3}^{\infty} \frac{(\SNR F_p)^\ell}{2\ell} \right) \left( w_2 \tau_1(f)^2 + V_2\big(\tau_2(f), c\big) + 2\sum_{\ell=3}^{\infty} \ell \tau_\ell(f)^2 \right) \\
    &= \left( -\frac{1}{2}\log(1 - \SNR F_p) + \left(\frac{F_d}{w_2} - \frac{F_p}{2}\right)\SNR + \left(\frac{G_p}{8} - \frac{F_p^2}{4}\right)\SNR^2 \right) V_{\mathrm{Wig}}(f, c),
\end{aligned}
\]
which proves \eqref{eq:Wigner_SNR_bound}. Equality holds if and only if \eqref{eq:Wigner_tau2_c_cond} holds and there exists a common non-zero constant $C_1 \neq 0$ such that
\begin{equation} \label{eq:Wigner_opt_Cheb_coeffs}
    \tau_1(f) = C_1 \frac{\sqrt{\SNR F_d}}{w_2}, \qquad \tau_2(f) = 0, \qquad \tau_\ell(f) = C_1 \frac{(\SNR F_p)^{\ell/2}}{2\ell} \quad (\ell \ge 3), \qquad c = \frac{C_1 \SNR}{2}.
\end{equation}
Reconstructing $f(x) = \tau_0(f) + 2\sum_{\ell=1}^\infty \tau_\ell(f) T_\ell(x/2)$ via the Chebyshev generating function identity
\begin{equation} \label{eq:Cheb_gen_identity_general}
    2\sum_{\ell=1}^{\infty} \frac{t^\ell}{\ell} T_\ell\left(\frac{x}{2}\right) = -\log\big(1 - tx + t^2\big) \qquad (|t| < 1,\; x \in [-2, 2])
\end{equation}
with $t = \sqrt{\SNR F_p}$, $T_1(x/2) = x/2$, and $T_2(x/2) = x^2/2 - 1$, we obtain \eqref{eq:Wigner_optimal_f_c_explicit}.
\end{proof}

\begin{proof}[Proof of Theorem \ref{thm:Wigner_S_CLT} and Corollary \ref{cor:Wigner_optimal_test}]
Applying the Chebyshev generating function identity
\eqref{eq:Cheb_gen_identity_general} with \(t=\sqrt{\SNR F_p}\)
to the explicit formula for \(f_\SNR^*\) in
Theorem~\ref{thm:Wigner_S_CLT}, and using
\(x=2T_1(x/2)\) and \(x^2=2+2T_2(x/2)\), we obtain
\[
\begin{aligned}
    \tau_0(f_\SNR^*) &= -\frac{\SNR F_p}{2}, &
    \tau_1(f_\SNR^*) &= \frac{\sqrt{\SNR F_d}}{w_2}, &
    \tau_2(f_\SNR^*) &= 0, &
    \tau_\ell(f_\SNR^*) &= \frac{(\SNR F_p)^{\ell/2}}{2\ell}
    \qquad (\ell\ge 3).
\end{aligned}
\]
Substituting these coefficients and \(c_\SNR^*=\SNR/2\) into
\eqref{eq:Wigner_mean_shift} and \eqref{eq:V_Wig_fc} gives
\[
\begin{aligned}
    V_{\mathrm{Wig}}(f_\SNR^*,c_\SNR^*)
    = \Delta m_{\mathrm{Wig}}(f_\SNR^*,c_\SNR^*,\SNR) 
    = \frac{\SNR F_d}{w_2}+\frac{\SNR^2 G_p}{8}
       +\sum_{\ell\ge 3}\frac{(\SNR F_p)^\ell}{2\ell}
     = 2\rho_L^{\mathrm{Wig}},
\end{aligned}
\]
where the last equality follows from \eqref{eq:intro_rho_Wigner}.

For the null mean, \eqref{eq:Wigner_null_mean} yields
\[
    m_{\mathrm{Wig}}(f_\SNR^*,c_\SNR^*,0)
    = -\frac14\log(1-\SNR F_p)-\frac{\SNR F_p}{4}
      +\frac{\wt{w}_4-3}{8}\SNR^2 F_p^2
    = m_0^{\mathrm{Wig}}(\SNR).
\]
The alternative mean is therefore
\(m_1^{\mathrm{Wig}}(\SNR)
  =m_0^{\mathrm{Wig}}(\SNR)+2\rho_L^{\mathrm{Wig}}\).
Applying Theorem~\ref{thm:Wigner_joint_CLT} with
\(\lambda=0\) and \(\lambda=\SNR\) gives the two Gaussian limits
in \eqref{eq:S_Wig_Gaussian_conv}, proving
Theorem~\ref{thm:Wigner_S_CLT}.

Thresholding $\mathcal{S}_\SNR^{\mathrm{Wig}}$ at the midpoint
$\tau_\SNR^{\mathrm{Wig}}
 = \frac{1}{2}(m_0^{\mathrm{Wig}}(\SNR) + m_1^{\mathrm{Wig}}(\SNR))
 = m_0^{\mathrm{Wig}}(\SNR) + \rho_L^{\mathrm{Wig}}$
yields the limiting sum of Type-I and Type-II errors
$\erfc(\sqrt{\rho_L^{\mathrm{Wig}}}/2)$,
proving Corollary \ref{cor:Wigner_optimal_test}.
\end{proof}

\section{Proof for Spiked Rectangular Model}\label{sec:rect_setup}

We now turn to the additive rank-one spiked rectangular model
\begin{equation}\label{eq:rect_model}
 Y=\sqrt{\lambda}\,\bsu\bsv^T+X\in\R^{K\times N}
\end{equation}
for testing \(\bsH_0:\lambda=0\) against \(\bsH_1:\lambda=\SNR>0\) as
\(K,N\to\infty\) with \(d:=K/N\to d_0\in(0,\infty)\). See also
Definition~2.4 of Jung, Chung, and Lee~\cite{JungChungLee2021}.

\subsection{Model Assumptions and Rescaled Chebyshev Basis}

Recall the assumptions on the rectangular model. We have \(|d-d_0|=O(N^{-1})\).
The spikes \(\bsu,\bsv\) are unit vectors satisfying
\(\|\bsu\|_\infty\le K^{-\phi}\) and \(\|\bsv\|_\infty\le N^{-\phi}\)
for some \(\phi>3/8\). The entries \(\sqrt N X_{ij}\) are independent with a
common smooth, positive, symmetric density \(p\) of variance one and finite
moments of all orders. The scores \(h^{(1)}=-p'/p\), \(h^{(2)}=p''/p\)
and all their derivatives are polynomially bounded. For \(Z\) of density \(p\),
recall that
\[
 \begin{aligned}
 F_p&=\E[h^{(1)}(Z)^2],&
 G_p&=\E[h^{(2)}(Z)^2],\\
 H_p&=\frac{1}{2F_p}\E[h^{(1)}(Z)^2 h^{(2)}(Z)],&
 \widetilde w_4&=\frac{1}{F_p^2}\E[h^{(1)}(Z)^4].
 \end{aligned}
\]
Given \(Y\), define the first- and second-score matrices by
\begin{equation}
 \tY_{ij}=\frac{h^{(1)}(\sqrt N Y_{ij})}{\sqrt{NF_p}},
 \qquad
 \hY_{ij}=\frac{h^{(2)}(\sqrt N Y_{ij})}{\sqrt N},
 \qquad 1\le i\le K,\quad 1\le j\le N .
\end{equation}
Under \(\bsH_0\), the entries \(\tY_{ij}\) are
i.i.d.\ and symmetric, with \(\E_0 \tY_{ij}^2=N^{-1}\) and
\(\E_0 \tY_{ij}^4=\widetilde w_4 N^{-2}\).

Let \(d_\pm=(1\pm\sqrt{d_0})^2\). The Marchenko--Pastur law
\(\mu_{\mathrm{MP}}=\mu_{\mathrm{MP},d_0}\) with aspect ratio \(d_0\) is
\begin{equation}\label{eq:MP_law}
 \dd\mu_{\mathrm{MP},d_0}(y)
 =\frac{\sqrt{(y-d_-)(d_+-y)}}{2\pi d_0 y}
     \mathbf 1_{[d_-,d_+]}(y)\,\dd y+(1-d_0^{-1})_+\,\delta_0(\dd y).
\end{equation}
For a real-valued function \(f\) analytic on a neighborhood of \([d_-,d_+]\),
set
\begin{equation}\label{eq:wt_f_def}
 \wt f(x)=f(\sqrt{d_0}\,x+1+d_0),\qquad -2\le x\le2 .
\end{equation}
Writing \(T_\ell(\cos\theta)=\cos(\ell\theta)\), define the Chebyshev coefficients
\begin{equation}\label{eq:tau_ell_def}
 \tau_\ell(\wt f)=\frac1\pi\int_{-2}^2
        T_\ell(x/2)\frac{\wt f(x)}{\sqrt{4-x^2}}\,\dd x,\qquad \ell\ge0 .
\end{equation}
Then the following expansion converges uniformly on \([-2,2]\):
\begin{equation}\label{eq:Cheb_expansion}
 \wt f(x)=\tau_0(\wt f)+2\sum_{\ell\ge1}\tau_\ell(\wt f)\,T_\ell(x/2).
\end{equation}

\subsection{Joint Central Limit Theorem for LSS and Entrywise Second-Score Sum}

Let \(\wt\mu_1\ge\cdots\ge\wt\mu_K\) be the eigenvalues of \(\tS=\tY\tY^T\).
If \(d_0>1\), assign \(f\) a value at zero and use this value for the
structural zero eigenvalues and the atom in \eqref{eq:MP_law}. Define
\begin{equation}\label{eq:S_N_fc_def}
 S_N^{\mathrm{rect}}(f,c)
 =\sum_{i=1}^K f(\wt\mu_i)+\frac c{\sqrt N}\sum_{i=1}^K\sum_{j=1}^N\hY_{ij}.
\end{equation}

\begin{thm}[Joint CLT for LSS and Entrywise Second-Score (Rectangular)]\label{thm:step2_joint_CLT}
Under the assumptions above, let \(0\le\lambda<\sqrt{d_0}/F_p\), let \(f\)
be real-valued and analytic on a neighborhood of \([d_-,d_+]\), and fix
\(c\in\R\). Then, as \(K,N\to\infty\),
\begin{equation}\label{eq:step2_CLT}
 S_N^{\mathrm{rect}}(f,c)-K\int f(y)\,\dd\mu_{\mathrm{MP},d}(y)
 \ \Rightarrow\ \caN\bigl(m_{\mathrm{rect}}(f,c,\lambda),V_{\mathrm{rect}}(f,c)\bigr).
\end{equation}
Here \(\mu_{\mathrm{MP},d}\) is the law in \eqref{eq:MP_law} with the sample aspect ratio \(d=K/N\).
The limiting variance is
\begin{equation}\label{eq:step2_var}
 \begin{aligned}
 V_{\mathrm{rect}}(f,c)&=V_{\tS}(f)+4c\sqrt{d_0}\,H_p\,\tau_1(\wt f)+c^2d_0G_p,\\
 V_{\tS}(f)&=(\widetilde w_4-1)\tau_1(\wt f)^2
                   +2\sum_{\ell\ge2}\ell\,\tau_\ell(\wt f)^2 .
 \end{aligned}
\end{equation}
The limiting mean at \(\lambda=0\) is
\begin{equation}\label{eq:step2_null_mean}
 m_{\mathrm{rect}}(f,c,0)
 =\frac{\wt f(2)+\wt f(-2)}4-\frac12\tau_0(\wt f)
     +(\widetilde w_4-3)\tau_2(\wt f).
\end{equation}
For \(0<\lambda<\sqrt{d_0}/F_p\), the mean shift is
\begin{equation}\label{eq:step2_mean}
 \begin{aligned}
 \Delta m_{\mathrm{rect}}(f,c,\lambda)
 &:=m_{\mathrm{rect}}(f,c,\lambda)-m_{\mathrm{rect}}(f,c,0)\\
 &=\frac{\lambda H_p}{\sqrt{d_0}}\,\tau_1(\wt f)
   +\frac{c\lambda}{2}G_p
   +\sum_{\ell\ge2}\left(\frac{\lambda F_p}{\sqrt{d_0}}\right)^\ell\tau_\ell(\wt f).
 \end{aligned}
\end{equation}
\end{thm}

\begin{proof}
Fix the spikes \(\bsu,\bsv\) and \(0\le\lambda<\sqrt{d_0}/F_p\), and take
expectations under this model unless indicated otherwise. Write
\[
 S_N^{\mathrm{rect}}(f,c)=\Tr f(\tS)+cU_N,\qquad
 U_N=\frac1{\sqrt N}\sum_{i,j}\hY_{ij},
\]
where the sum ranges over \(1\le i\le K\) and \(1\le j\le N\).
Both terms use the same noise entries. We first extract from \(U_N\) the part
that contributes to the fluctuation of \(\Tr\tS\). We can then absorb that
part into \(f\) and compare the remaining sum with an independent copy.

Fix \((i,j)\) and, for this entry, write
\[
 X=\sqrt N\,\tY_{ij}=\frac{h^{(1)}(Z_{ij}+\delta_{ij})}{\sqrt{F_p}},
 \qquad Y=\sqrt N\,\hY_{ij}=h^{(2)}(Z_{ij}+\delta_{ij}),
 \qquad \delta_{ij}=\sqrt{\lambda N}\,u_iv_j ,
\]
where \(Z_{ij}=\sqrt N X_{ij}\) has density \(p\). We now orthogonally project \(Y\) in \(L^2\) onto the subspace spanned by \(1, X,\) and \(X^2\). Writing \(a_{ij}\) and \(b_{ij}\) for the corresponding
projection coefficients, we obtain
\begin{equation}\label{eq:rect_projection_orth}
 \begin{aligned}
 r_{ij}&{}:=Y-\E Y-a_{ij}(X-\E X)-b_{ij}(X^2-\E X^2),\\
 \E r_{ij}&=\E[r_{ij}X]=\E[r_{ij}X^2]=0 .
 \end{aligned}
\end{equation}
Solving the orthogonality conditions in
\eqref{eq:rect_projection_orth} for \(a_{ij}\) and \(b_{ij}\)
gives
\[
 \binom{a_{ij}}{b_{ij}}
 =
 \begin{pmatrix}
  \Var(X) & \Cov(X,X^2) \\
  \Cov(X,X^2) & \Var(X^2)
 \end{pmatrix}^{-1}
 \binom{\Cov(X,Y)}{\Cov(X^2,Y)}.
\]
We now verify that the covariance matrix is invertible for
all sufficiently large \(N\) and estimate the projection
coefficients uniformly in \(i,j\).
At \(\lambda=0\), \(X\) is odd and \(Y\) is even as functions of \(Z_{ij}\).
Hence \(\Cov_0(X,Y)=\Cov_0(X,X^2)=0\), while
\[
 \Var_0 X=1,\qquad \Var_0(X^2)=\widetilde w_4-1,\qquad
 \Cov_0(X^2,Y)=\frac{\E[(h^{(1)}(Z_{ij}))^2h^{(2)}(Z_{ij})]}{F_p}=2H_p .
\]
Here \(\widetilde w_4-1>0\) since \(h^{(1)}\) is continuous, vanishes at
zero, and has positive second moment under the positive density \(p\).
Under the alternative, \(\max_{i,j}|\delta_{ij}|\le\sqrt{\lambda N}\,
\|\bsu\|_\infty\|\bsv\|_\infty=o(1)\). The polynomial derivative bounds give
\(\|h^{(k)}(Z_{ij}+\delta_{ij})-h^{(k)}(Z_{ij})\|_{L^q}
\le C_q|\delta_{ij}|\) for \(k=1,2\) and fixed \(q\). Thus the covariances
differ from their null values by \(O(|\delta_{ij}|)\), uniformly in the entry.
Since~\(\widetilde w_4-1>0\), the covariance matrix is
uniformly invertible for all sufficiently large \(N\).
Substituting these estimates into the expression for the
projection coefficients yields
\[
 \begin{aligned}
 \binom{a_{ij}}{b_{ij}}
 &=
 \left(
 \begin{pmatrix}
  1 & 0 \\
  0 & \widetilde w_4-1
 \end{pmatrix}
 +O(|\delta_{ij}|)
 \right)^{-1}
 \left(
 \binom{0}{2H_p}+O(|\delta_{ij}|)
 \right)\\
 &=
 \begin{pmatrix} 0 \\[2pt] \dfrac{2H_p}{\widetilde w_4-1} \end{pmatrix}
 +O(|\delta_{ij}|).
 \end{aligned}
\]
Since \(\Var_0Y=G_p\),
orthogonality also gives
\[
 \E r_{ij}^2=\Var Y-a_{ij}\Cov(X,Y)-b_{ij}\Cov(X^2,Y)
 =G_p-\frac{4H_p^2}{\widetilde w_4-1}+o(1)
\]
uniformly. The residuals have bounded moments of every fixed order.

Divide the first identity in \eqref{eq:rect_projection_orth} by \(N\) and sum over \(i,j\).
Replacing the coefficients by their limits costs \(o_{L^2}(1)\), since the
errors are centered and independent across entries and their total variance is
at most \(CN^{-2}\sum_{i,j}\delta_{ij}^2=C\lambda/N\).
Each square occurs once in \(\Tr\tS=\sum_{i,j}\tY_{ij}^2\). It follows that
\[
 U_N-\E U_N=\frac{2H_p}{\widetilde w_4-1}
 \big(\Tr\tS-\E\Tr\tS\big)+\frac1N\sum_{i,j}r_{ij}+o_{L^2}(1).
\]
Set \(a=2cH_p/(\widetilde w_4-1)\) and \(g(y)=f(y)+ay\).
The first moment of \(\mu_{\mathrm{MP},d}\) is one, so
\(K\int(g-f)\,\dd\mu_{\mathrm{MP},d}=aK\).
The projection identity now gives
\begin{equation}\label{eq:rect_projection_trace}
 \begin{aligned}
 S_N^{\mathrm{rect}}(f,c)-K\int f\,\dd\mu_{\mathrm{MP},d}
 &=\Tr g(\tS)-K\int g\,\dd\mu_{\mathrm{MP},d}
      +\frac cN\sum_{i,j}r_{ij}\\
 &\quad+c\,\E_\lambda U_N-a\bigl(\E_\lambda\Tr\tS-K\bigr)+o_P(1).
 \end{aligned}
\end{equation}

To factor the joint characteristic function, replace the residuals
in lexicographic order by independent copies \(r'_{ij}\), independent also of
\(\tY\). Just before replacing \(r_{ij}\), the residual sum is
\[
  \frac1N\left(\sum_{(a,b)<(i,j)}r'_{ab}
        +r_{ij}+\sum_{(a,b)>(i,j)}r_{ab}\right).
\]
Condition on the entries and copies at all other positions, writing
\(\E_{ij}\) for the remaining expectation. The two outer sums contribute
a common phase. To isolate \(X=\sqrt N\,\tY_{ij}\) in the trace, write
\[
 \mathcal H=\begin{pmatrix}0&\tY\\ \tY^T&0\end{pmatrix},
 \qquad
 \mathcal H^2=\begin{pmatrix}\tS&0\\0&\tY^T\tY\end{pmatrix}.
\]
As in the proof of Theorem~\ref{thm:Wigner_joint_CLT}, choose
\(g_*\in C_c^\infty(\R)\) agreeing with \(g\) near \([d_-, d_+]\) and at any structural zero. Since \(g-g_*\) vanishes identically on an open neighborhood
of \([d_-,d_+]\), it is analytic on that neighborhood.
Thus, the marginal LSS CLT used below, applied to \(g-g_*\),
gives \(\Tr(g-g_*)(\tS)=o_P(1)\), since the MP centering
is zero for large \(N\) and the limiting mean and variance
all vanish.
The two blocks of \(\mathcal H^2\) have the same nonzero eigenvalues, so
\[
 \Tr g_*(\tS)=\tfrac12\Tr g_*(\mathcal H^2)+\tfrac{K-N}{2}g_*(0).
\]
Set entries \((i,K+j)\) and \((K+j,i)\) of \(\mathcal H\) to zero to obtain
\(\mathcal H^{(ij)}\). For fixed real \(u,v\), put
\[
 U=\frac{E_{i,K+j}+E_{K+j,i}}{\sqrt N},\qquad
 F(t)=\exp\!\left(iu\left[\tfrac12\Tr g_*\big((\mathcal H^{(ij)}+tU)^2\big)
                             +\tfrac{K-N}{2}g_*(0)\right]\right),
\]
where \(E_{ab}\) is the \((a,b)\) matrix unit. Then
\(F(X)=e^{iu\Tr g_*(\tS)}\) throughout the comparison. After removing the
common phase, the conditional difference is
\(\E_{ij}[F(X)(e^{iv r_{ij}/N}-e^{iv r'_{ij}/N})]\).

First expand each residual exponential. For either \(z=r_{ij}\) or
\(z=r'_{ij}\), Taylor's formula gives
\[
 e^{ivz/N}=1+\frac{ivz}{N}-\frac{v^2z^2}{2N^2}+\varepsilon_N(z),
 \qquad |\varepsilon_N(z)|\le\frac{|v|^3|z|^3}{6N^3}.
\]
The constant terms cancel. Since \(|F(X)|=1\) and the third moments are
uniformly bounded, subtracting the expansions gives
\[
 \begin{aligned}
 &\E_{ij}\!\left[F(X)(e^{iv r_{ij}/N}-e^{iv r'_{ij}/N})\right]\\
 &\quad=\frac{iv}{N}\E_{ij}[(r_{ij}-r'_{ij})F(X)]
  -\frac{v^2}{2N^2}\E_{ij}[(r_{ij}^2-(r'_{ij})^2)F(X)]+O_v(N^{-3}).
 \end{aligned}
\]
Now expand the spectral factor \(F(X)\) in these two terms. In the first,
the projection in \eqref{eq:rect_projection_orth} gives \(\E[r_{ij}X^k]=0\) for \(k=0,1,2\).
The corresponding moments of the copy vanish by independence, since
\(\E_{ij}[r'_{ij}X^k]=\E r'_{ij}\,\E X^k=0\).
Since \(F(0),F'(0),F''(0)\) are fixed under \(\E_{ij}\), multiplying the Taylor
expansion by \(r_{ij}-r'_{ij}\) leaves only the remainder in expectation.
\[
 \begin{aligned}
 F(X)&=F(0)+XF'(0)+\tfrac12 X^2F''(0)
       +\frac{X^3}{2}\int_0^1(1-s)^2 F'''(sX)\,\dd s,\\
 \E_{ij}[(r_{ij}-r'_{ij})F(X)]
 &=\E_{ij}\!\left[(r_{ij}-r'_{ij})\frac{X^3}{2}
              \int_0^1(1-s)^2 F'''(sX)\,\dd s\right].
 \end{aligned}
\]
In the term with prefactor \(N^{-2}\), only the constant needs to be removed.
The two residuals have the same second moment, so
\[
 \begin{aligned}
 \E_{ij}[(r_{ij}^2-(r'_{ij})^2)F(X)]
 &=\E_{ij}[(r_{ij}^2-(r'_{ij})^2)(F(X)-F(0))]\\
 &=\E_{ij}\!\left[(r_{ij}^2-(r'_{ij})^2)X\int_0^1 F'(sX)\,\dd s\right].
 \end{aligned}
\]

Since \(s\mapsto g_*(s^2)\) is smooth and compactly supported, its Fourier
transform has finite moments through order three. Duhamel's formula inserts
one \(U\) per derivative. Taking one factor in trace norm and the others in
operator norm gives, for \(k=1,2,3\),
\[
 \left|\frac{\dd^k}{\dd t^k}\Tr g_*\big((\mathcal H^{(ij)}+tU)^2\big)\right|
 \le C_{k,g_*}\|U\|_1\|U\|_{\mathrm{op}}^{k-1}
 \le 2C_{k,g_*}N^{-k/2}.
\]
The chain rule then gives \(\|F^{(k)}\|_\infty\le C_{g_*,u}N^{-k/2}\).
Applying this to the two integral remainders and using the uniform moments yields
\[
 \begin{aligned}
 \frac1N\left|\E_{ij}[(r_{ij}-r'_{ij})F(X)]\right|
 &\le \frac{C}{N^{5/2}}\E_{ij}[|r_{ij}-r'_{ij}|\,|X|^3],\\
 \frac1{N^2}\left|\E_{ij}[(r_{ij}^2-(r'_{ij})^2)F(X)]\right|
 &\le \frac{C}{N^{5/2}}\E_{ij}[|r_{ij}^2-(r'_{ij})^2|\,|X|].
 \end{aligned}
\]
Summing the \(O(N^{-5/2})\) replacement errors over \(KN\) entries costs
\(O(N^{-1/2})\). The copied sum is independent of \(\tY\) and has the
original law. As in the proof of Theorem~\ref{thm:Wigner_joint_CLT},
\(\Tr g(\tS)-\Tr g_*(\tS)=o_P(1)\) implies that replacing \(g_*\) by \(g\)
changes the joint characteristic function and the product of the marginals
by \(o(1)\) each.
Including the centering phase gives
\begin{equation}\label{eq:rect_projection_ind}
 \begin{aligned}
 &\E\!\left[e^{iu(\Tr g(\tS)-K\int g\,\dd\mu_{\mathrm{MP},d})}
                 e^{(iv/N)\sum_{i,j}r_{ij}}\right]\\
 &\qquad=\E e^{iu(\Tr g(\tS)-K\int g\,\dd\mu_{\mathrm{MP},d})}
          \,\E e^{(iv/N)\sum_{i,j}r_{ij}}+o(1).
 \end{aligned}
\end{equation}

The null LSS CLT~\cite[Theorem~2.1]{ZhengBaiYao2015} and the spike
comparison in~\cite[proof of Theorem~5.6, Eqs.~(C.80)--(C.86)]{JungChungLee2021}
give the following limit for the first factor in \eqref{eq:rect_projection_ind}.
\[
 \E e^{iu(\Tr g(\tS)-K\int g\,\dd\mu_{\mathrm{MP},d})}
 \longrightarrow
 \exp\!\left(iu\,m_{\mathrm{rect}}(g,0,\lambda)-\tfrac12u^2 V_{\tS}(g)\right),
\]
where
\[
 \begin{aligned}
 m_{\mathrm{rect}}(g,0,\lambda)
  &=\frac{\wt g(2)+\wt g(-2)}4-\frac12\tau_0(\wt g)
        +(\widetilde w_4-3)\tau_2(\wt g)\\
  &\quad+\frac{\lambda H_p}{\sqrt{d_0}}\tau_1(\wt g)
        +\sum_{\ell\ge2}\left(\frac{\lambda F_p}{\sqrt{d_0}}\right)^\ell
           \tau_\ell(\wt g),\\
 V_{\tS}(g)&=(\widetilde w_4-1)\tau_1(\wt g)^2
        +2\sum_{\ell\ge2}\ell\,\tau_\ell(\wt g)^2 .
 \end{aligned}
\]

The residuals are independent across entries, so
\[
 \Var\!\left(\frac1N\sum_{i,j}r_{ij}\right)
 \longrightarrow d_0\left(G_p-\frac{4H_p^2}{\widetilde w_4-1}\right).
\]
Lyapunov's condition follows from
\(N^{-3}\sum_{i,j}\E|r_{ij}|^3=O(N^{-1})\) when the limit is positive.
At zero variance the sum tends to zero in \(L^2\). Set \(v=cu\) in
\eqref{eq:rect_projection_ind}. Since \(g(y)=f(y)+ay\), only the first
positive-degree coefficient changes, by
\(\tau_1(\wt g)-\tau_1(\wt f)=a\sqrt{d_0}\). Hence
\[
 \begin{aligned}
 V_{\tS}(g)-V_{\tS}(f)
 &=(\widetilde w_4-1)\big(\tau_1(\wt g)^2-\tau_1(\wt f)^2\big)\\
 &=4c\sqrt{d_0}\,H_p\,\tau_1(\wt f)+\frac{4c^2d_0H_p^2}{\widetilde w_4-1},\\
 V_{\mathrm{rect}}(f,c)
 &=V_{\tS}(g)+c^2d_0\left(G_p-\frac{4H_p^2}{\widetilde w_4-1}\right)\\
 &=V_{\tS}(f)+4c\sqrt{d_0}\,H_p\,\tau_1(\wt f)+c^2d_0G_p .
 \end{aligned}
\]

It remains to evaluate the two deterministic terms in \eqref{eq:rect_projection_trace}.
For \(Z\) with density \(p\), the two functions \(h^{(2)}\) and
\((h^{(1)})^2/F_p\) are even. Their odd Taylor terms thus vanish in
expectation. Since \(p''=h^{(2)}p\), two integrations by parts give
\[
 \begin{aligned}
 \E h^{(2)}(Z+\delta)
 &=\frac{\delta^2}{2}\int h^{(2)}(z)p''(z)\,\dd z+O(\delta^4)
   =\frac{G_p}{2}\delta^2+O(\delta^4),\\
 \frac1{F_p}\E[h^{(1)}(Z+\delta)^2]
 &=1+\frac{\delta^2}{2F_p}\int h^{(1)}(z)^2 p''(z)\,\dd z+O(\delta^4)
   =1+H_p\delta^2+O(\delta^4).
 \end{aligned}
\]
The remainders are uniform for \(|\delta|\le1\) by the score derivative
bounds. Here \(\sum_{i,j}\delta_{ij}^2=\lambda N\) and
\(N^{-1}\sum_{i,j}\delta_{ij}^4\le\lambda\max_{i,j}\delta_{ij}^2=o(1)\).
Summing the two expansions over the entries and dividing by \(N\) gives
\[
 \E_\lambda U_N=\frac{\lambda G_p}{2}+o(1),\qquad
 \E_\lambda\Tr\tS-K=\lambda H_p+o(1).
\]

The linear test \(y\mapsto y\) has zero null mean and only one positive-degree
coefficient, \(\tau_1=\sqrt{d_0}\), so its spectral mean is \(\lambda H_p\).
By linearity and \eqref{eq:rect_projection_trace},
\[
 \begin{aligned}
 m_{\mathrm{rect}}(f,c,\lambda)
 &=m_{\mathrm{rect}}(g,0,\lambda)+c\lambda G_p/2-a\lambda H_p\\
 &=m_{\mathrm{rect}}(f,0,\lambda)+c\lambda G_p/2 .
 \end{aligned}
\]
At \(\lambda=0\) this gives \eqref{eq:step2_null_mean}. Subtracting this null
mean for \(\lambda>0\) gives \eqref{eq:step2_mean}.
\end{proof}

\subsection{Optimization of $(f,c)$ for the Spiked Rectangular Model}

We now determine the optimal spectral test function $f_\SNR^*$ and optimal weight $c_\SNR^*$ that maximize the asymptotic signal-to-noise ratio of the rectangular joint statistic $S_N^{\mathrm{rect}}(f, c)$:
\begin{equation} \label{eq:SNR_rect_def}
    \mathrm{SNR}_{\mathrm{rect}}(f, c; \SNR) := \frac{|\Delta m_{\mathrm{rect}}(f, c, \SNR)|}{\sqrt{V_{\mathrm{rect}}(f, c)}}.
\end{equation}

\begin{thm}[Optimal Function and Weight for the Spiked Rectangular Model] \label{thm:step3_optimal}
Suppose Assumption \ref{assump:rect} holds, $\SNR \in (0, \sqrt{d_0}/F_p)$, and $\Delta_p>0$. Then for any function $f$ analytic on an open neighborhood of $[d_-, d_+]$ and any constant $c \in \R$ (not both trivial),
\begin{equation} \label{eq:step3_SNR_bound}
	\frac{|\Delta m_{\mathrm{rect}}(f, c, \SNR)|}{\sqrt{V_{\mathrm{rect}}(f, c)}} \le \frac{|\Delta m_{\mathrm{rect}}(f_\SNR^*, c_\SNR^*, \SNR)|}{\sqrt{V_{\mathrm{rect}}(f_\SNR^*, c_\SNR^*)}} = \sqrt{ -\frac{1}{2}\log\left(1 - \frac{\SNR^2 F_p^2}{d_0}\right) + \frac{\SNR^2}{d_0}\left(\frac{G_p}{4} - \frac{F_p^2}{2}\right) },
\end{equation}
where the optimal function $f_\SNR^*$ and optimal constant $c_\SNR^*$ are given explicitly by
\begin{equation} \label{eq:step3_opt_fc}
\begin{aligned}
	f_\SNR^*(y) &:= -\frac{1}{2}\log\left(1 - \frac{\SNR F_p}{d_0}(y - 1 - d_0) + \frac{\SNR^2 F_p^2}{d_0}\right) - \frac{\SNR F_p}{2d_0}(y - 1 - d_0), \\
    c_\SNR^* &:= \frac{\SNR}{2 d_0}.
\end{aligned}
\end{equation}
Equivalently, in the rescaled variable $x = \frac{y - (1 + d_0)}{\sqrt{d_0}} \in [-2, 2]$,
\begin{equation} \label{eq:step3_opt_wt_f}
	\wt{f}_\SNR^*(x) = -\frac{1}{2}\log\left(1 - \frac{\SNR F_p}{\sqrt{d_0}}x + \frac{\SNR^2 F_p^2}{d_0}\right) - \frac{\SNR F_p}{2\sqrt{d_0}}x.
\end{equation}
Equality holds in \eqref{eq:step3_SNR_bound} if and only if $(f(y), c) = \big(C_1 f_\SNR^*(y) + C_2,\, C_1 c_\SNR^*\big)$ for some constants $C_1 \neq 0$ and $C_2 \in \R$.
\end{thm}

\begin{proof}
By Theorem \ref{thm:step2_joint_CLT}, the asymptotic mean shift and limiting variance of $S_N^{\mathrm{rect}}(f, c)$ are given by
\[
    \Delta m_{\mathrm{rect}}(f, c, \SNR) = \left( \frac{\SNR H_p}{\sqrt{d_0}}\,\tau_1(\wt{f}) + \frac{c\SNR}{2}\,G_p \right) + \sum_{\ell=2}^{\infty} \left(\frac{\SNR F_p}{\sqrt{d_0}}\right)^\ell \tau_\ell(\wt{f})
\]
and
\[
		V_{\mathrm{rect}}(f, c) = V_1\big(\tau_1(\wt{f}), c\big) + 2\sum_{\ell=2}^{\infty} \ell\,\tau_\ell(\wt{f})^2,
\]
where the quadratic form on the coupled two-dimensional subspace spanned by $v := \begin{pmatrix} \tau_1(\wt{f}) \\ c \end{pmatrix} \in \R^2$ is
\[
    V_1(\tau_1, c) := (\wt{w}_4 - 1)\,\tau_1^2 + 4c\sqrt{d_0}\,H_p\,\tau_1 + c^2 d_0 G_p = v^T A v,
\]
with matrix $A$ and linear mean-shift vector $b$ defined by
\begin{equation} \label{eq:A_b_rect}
    A := \begin{pmatrix} \wt{w}_4 - 1 & 2\sqrt{d_0}\,H_p \\ 2\sqrt{d_0}\,H_p & d_0 G_p \end{pmatrix}, \qquad b := \begin{pmatrix} \frac{\SNR}{\sqrt{d_0}}\,H_p \\ \frac{\SNR}{2}\,G_p \end{pmatrix}.
\end{equation}
Under the condition $\det(A) = d_0\big(G_p(\wt{w}_4 - 1) - 4H_p^2\big) > 0$, the symmetric matrix $A$ is strictly positive definite. Observe that the vector $b$ is an exact scalar multiple of the second column of $A$:
\begin{equation} \label{eq:b_Avstar_rect}
    b = \frac{\SNR}{2 d_0} \begin{pmatrix} 2\sqrt{d_0}\,H_p \\ d_0 G_p \end{pmatrix} = A v^*, \qquad \text{where} \qquad v^* := \begin{pmatrix} 0 \\ \frac{\SNR}{2 d_0} \end{pmatrix}.
\end{equation}
Therefore, by the Cauchy--Schwarz inequality with respect to the $A$-inner product $\langle u, v \rangle_A := u^T A v$, we have for any $v = \begin{pmatrix} \tau_1(\wt{f}) \\ c \end{pmatrix} \in \R^2$:
\begin{equation} \label{eq:CS_V1_block}
    (b^T v)^2 = \langle v^*, v \rangle_A^2 \le \langle v^*, v^* \rangle_A \langle v, v \rangle_A = \left(\frac{\SNR^2 G_p}{4d_0}\right) V_1\big(\tau_1(\wt{f}), c\big),
\end{equation}
with equality if and only if $v = C_1 v^*$ for some scalar $C_1 \in \R$, i.e.,
\begin{equation} \label{eq:tau1_c_opt_cond}
    \tau_1(\wt{f}) = 0, \qquad c = C_1 \frac{\SNR}{2 d_0}.
\end{equation}

Next, we apply the Cauchy--Schwarz inequality across the coupled $(\tau_1, c)$ block and all higher Chebyshev modes $\ell \ge 2$:
\[
\begin{aligned}
    \big(\Delta m_{\mathrm{rect}}(f, c, \SNR)\big)^2 &= \left( b^T v + \sum_{\ell=2}^{\infty} \frac{(\SNR F_p / \sqrt{d_0})^\ell}{\sqrt{2\ell}} \cdot \sqrt{2 \ell}\,\tau_\ell(\wt{f}) \right)^2 \\
		&\le \left( \frac{\SNR^2 G_p}{4d_0} + \sum_{\ell=2}^{\infty} \frac{1}{2\ell}\left(\frac{\SNR^2 F_p^2}{d_0}\right)^\ell \right) \left( V_1\big(\tau_1(\wt{f}), c\big) + 2\sum_{\ell=2}^{\infty} \ell\,\tau_\ell(\wt{f})^2 \right) \\
		&= \left( -\frac{1}{2}\log\left(1 - \frac{\SNR^2 F_p^2}{d_0}\right) + \frac{\SNR^2}{d_0}\left(\frac{G_p}{4} - \frac{F_p^2}{2}\right) \right) V_{\mathrm{rect}}(f, c),
\end{aligned}
\]
which proves the upper bound \eqref{eq:step3_SNR_bound}.

Equality holds in the joint Cauchy--Schwarz inequality if and only if \eqref{eq:tau1_c_opt_cond} holds and there exists a common non-zero constant $C_1 \neq 0$ such that
\begin{equation} \label{eq:opt_Cheb_rect}
    \tau_1(\wt{f}) = 0, \qquad \tau_\ell(\wt{f}) =  \frac{C_1}{2\ell}\left(\frac{\SNR F_p}{\sqrt{d_0}}\right)^\ell \quad (\ell \ge 2), \qquad c = C_1 \frac{\SNR}{2 d_0}.
\end{equation}
Reconstructing $\wt{f}(x) = \tau_0(\wt{f}) + 2\sum_{\ell=1}^\infty \tau_\ell(\wt{f}) T_\ell(x/2)$ via the Chebyshev generating function identity \eqref{eq:Cheb_gen_identity_general} with $t = \frac{\SNR F_p}{\sqrt{d_0}}$ and $2T_1(x/2) = x$, we obtain
\[
\begin{aligned}
	\wt{f}(x) &= \tau_0(\wt{f}) + C_1 \sum_{\ell=2}^{\infty} \frac{1}{\ell}\left(\frac{\SNR F_p}{\sqrt{d_0}}\right)^\ell T_\ell\left(\frac{x}{2}\right) \\
    &= \tau_0(\wt{f}) + C_1 \left[ \sum_{\ell=1}^{\infty} \frac{1}{\ell}\left(\frac{\SNR F_p}{\sqrt{d_0}}\right)^\ell T_\ell\left(\frac{x}{2}\right) - \left(\frac{\SNR F_p}{\sqrt{d_0}}\right) T_1\left(\frac{x}{2}\right) \right] \\
		&= C_1 \left[ -\frac{1}{2}\log\left(1 - \frac{\SNR F_p}{\sqrt{d_0}}x + \frac{\SNR^2 F_p^2}{d_0}\right) - \frac{\SNR F_p}{2\sqrt{d_0}}x \right] + C_2,
\end{aligned}
\]
where $C_2 = \tau_0(\wt{f})$. Substituting $x = \frac{y - 1 - d_0}{\sqrt{d_0}}$ and setting $C_1 = 1$, $C_2 = 0$ yields $f_\SNR^*(y)$ and $c_\SNR^*$ in \eqref{eq:step3_opt_fc}. This completes the proof of Theorem \ref{thm:step3_optimal}.
\end{proof}

\begin{proof}[Proof of Theorem \ref{thm:rect_S_CLT} and Corollary \ref{cor:rect_optimal_test}]
Set \(t=\SNR F_p/\sqrt{d_0}\). The expansion in \eqref{eq:step3_opt_wt_f}
and \eqref{eq:Cheb_gen_identity_general} gives
\[
 \tau_0(\wt f_\SNR^*)=\tau_1(\wt f_\SNR^*)=0,\qquad
 \tau_\ell(\wt f_\SNR^*)=\frac{t^\ell}{2\ell},\quad \ell\ge2 .
\]
Hence \eqref{eq:step2_null_mean} gives
\[
 m_{\mathrm{rect}}(f_\SNR^*,c_\SNR^*,0)
 =-\frac14\log(1-t^2)+\frac{\widetilde w_4-3}{4}t^2
 =m_0^{\mathrm{rect}}(\SNR).
\]
Substitution into \eqref{eq:step2_var} and \eqref{eq:step2_mean}, with
\(c_\SNR^*=\SNR/(2d_0)\), yields
\[
 \begin{aligned}
 V_{\mathrm{rect}}(f_\SNR^*,c_\SNR^*)
 &=\Delta m_{\mathrm{rect}}(f_\SNR^*,c_\SNR^*,\SNR)\\
 &=\frac{\SNR^2G_p}{4d_0}
     +\sum_{\ell\ge2}\frac{t^{2\ell}}{2\ell}
 =2\rho_L^{\mathrm{rect}} .
 \end{aligned}
\]
Theorem~\ref{thm:step2_joint_CLT} now gives the two Gaussian limits in
\eqref{eq:S_rect_Gaussian_conv}. At their midpoint
\(\tau_{\mathrm{mid}}=m_0^{\mathrm{rect}}(\SNR)+\rho_L^{\mathrm{rect}}\),
each limiting error equals the upper standard normal tail at
\(\sqrt{\rho_L^{\mathrm{rect}}/2}\). Their sum is therefore
\(\erfc(\sqrt{\rho_L^{\mathrm{rect}}}/2)\).
\end{proof}

\section{Proof of Theorem \ref{thm:diff_error} and Corollary \ref{cor:LSS_optimal_density}} \label{sec:diff_error_proof}
Here, we prove Theorem \ref{thm:diff_error} and Corollary \ref{cor:LSS_optimal_density}.
\begin{proof}[Proof of Theorem \ref{thm:diff_error}]
	Note that $\E[h^{(1)}(Z)^4]=F_p^2\wt w_4,\; \E[h^{(1)}(Z)^2 h^{(2)}(Z)]=2F_p H_p$.
	Expanding $D(a,b)=\E[(h^{(2)}(Z)-ah^{(1)}(Z)^2-b)^2]$ yields
\begin{align*}
 D(a,b)
 &=\E[h^{(2)}(Z)^2]+a^2\E[h^{(1)}(Z)^4]+b^2-2a\,\E[h^{(1)}(Z)^2h^{(2)}(Z)]-2b\,\E[h^{(2)}(Z)]+2ab\,\E[h^{(1)}(Z)^2]\\
 &=G_p+a^2F_p^2\wt w_4+b^2-4aF_pH_p+2abF_p .
\end{align*}
If $\Var(h^{(1)}(Z)^2)=F_p^2(\wt w_4-1)=0$, then $h^{(1)}(Z)^2$ is constant on $\mathbb R$.
Symmetry gives $h^{(1)}(0)=0$, forcing $h^{(1)}\equiv0$.
Thus \(\Var(h^{(1)}(Z)^2)=F_p^2(\widetilde w_4-1)>0\).

To find a minimizer $(a',b')$, the equation $\partial_b D=2b+2aF_p=0$ gives $b'=-a'F_p$.
Substituting into $D$ and minimizing the resulting strictly convex quadratic gives
\begin{align*}
 D(a,-aF_p)&=G_p+a^2F_p^2(\wt w_4-1)-4aF_pH_p,\\
 \partial_a D(a,-aF_p)&=2aF_p^2(\wt w_4-1)-4F_pH_p=0,  \implies a'=\frac{2H_p}{F_p(\wt w_4-1)} .
\end{align*}
It follows that
\[ \Delta_p =D(a',b')=G_p+\frac{4H_p^2}{\wt w_4-1}-\frac{8H_p^2}{\wt w_4-1}=G_p-\frac{4H_p^2}{\wt w_4-1}.\]

Comparing with the known results of purely spectral LSS tests of Wigner case in \cite{ChungLee2022}, $2(\rho_L^{\mathrm{Wig}}-\rho_{\mathrm{LSS}}^{\mathrm{Wig}})=\omega^2\Delta_p/8$ and for the rectangular case in \cite{JungChungLee2021}, $2(\rho_L^{\mathrm{rect}}-\rho_{\mathrm{LSS}}^{\mathrm{rect}})=\omega^2\Delta_p/(4d_0)$.
\end{proof}

\begin{proof}[Proof of Corollary \ref{cor:LSS_optimal_density}]
	Let $h=h^{(1)}$.
	By Theorem \ref{thm:diff_error}, $\Delta_p=0$ if the purely spectral LSS test is optimal.
	To identify the densities satisfying 
	\begin{equation}\label{eq:optimal_condition}
		h^{(2)}=\frac{2H_p}{F_p(\wt w_4-1)}(h^2-F_p),
	\end{equation}
	use $p'=-hp$ and $h^{(2)}=h^2-h'$. 
	Integration by parts gives
\[
	\E[h^4]=-\int_{\mathbb R} h^3p'\,dx
	=-\bigl[h^3p\bigr]_{-\infty}^{\infty}
	+3\int_{\mathbb R} h^2 h' p\,dx=3\E[h^2 h'] .
\]
Indeed, \(h^3p\) and its derivative \((3h^2h'-h^4)p\) are integrable by
Assumption \ref{assump:model}, so \(h^3p\) tends to zero at both ends. Consequently,
\[
 2F_pH_p=\E[h^2h^{(2)}]=\E[h^4]-\E[h^2h']
 =\tfrac23\E[h^4]=\tfrac23F_p^2\widetilde w_4>0 .
\]
In particular \(H_p=F_p\widetilde w_4/3>0\). The projection coefficients are
\(a=2H_p/[F_p(\widetilde w_4-1)]>0\) and \(b=-aF_p\).
Thus \eqref{eq:optimal_condition} and symmetry reduce the problem to
\[
 h'=(1-a)h^2+aF_p,\qquad h(0)=0 .
\]

This differential equation has a unique local solution for each \(a>0\).
Positivity and smoothness of \(p\) require \(h=-p'/p\) to exist on all of
\(\mathbb R\).

For \(0<a<1\), the solution
\[
 h(x)=\sqrt{\frac{aF_p}{1-a}}\,
       \tan\!\left(\sqrt{aF_p(1-a)}\,x\right)
\]
has a pole at \(x=\pi/(2\sqrt{aF_p(1-a)})\). This rules out \(0<a<1\).

For \(a=1\), we have \(h'=F_p\), so \(h(x)=F_px\) and
\(p(x)=C\exp(-F_px^2/2)\). Unit variance forces \(F_p=1\), and normalization
gives \(p(x)=(2\pi)^{-1/2}e^{-x^2/2}\).

For \(a>1\), set \(\alpha=1/(a-1)\) and
\(s=\sqrt{aF_p(a-1)}\). The solution is
\[
 h(x)=\sqrt{\frac{aF_p}{a-1}}\,
       \tanh\!\left(\sqrt{aF_p(a-1)}\,x\right)
     =\alpha s\tanh(sx) .
\]
Integrating \(p'/p=-h\) gives \(p(x)=C\sech^\alpha(sx)\).

Putting \(u=\tanh(sx)\) gives
\[
 \int_{\mathbb R}\sech^\alpha(sx)\,dx
 =\frac1s\int_{-1}^1(1-u^2)^{\alpha/2-1}\,du
 =\frac{B(1/2,\alpha/2)}{s}.
\]
Thus \(C=s/B(1/2,\alpha/2)\). For \(Z\) with this normalized density,
the substitution \(u=e^{2sx}\) in the moment-generating integral yields
\[
 \E e^{tZ}
 =\frac{B(\alpha/2+t/(2s),\,\alpha/2-t/(2s))}
        {B(\alpha/2,\alpha/2)},\qquad |t|<\alpha s .
\]
Using \(B(u,v)=\Gamma(u)\Gamma(v)/\Gamma(u+v)\) and differentiating the
logarithm twice at \(t=0\) gives
\[
 \Var(Z)=\frac{\psi_1(\alpha/2)}{2s^2}.
\]
The unit-variance scale is therefore \(s=b_\alpha\).

Conversely, for the standard Gaussian density, \(h(x)=x\) and \(h^{(2)}(x)=x^2-1\).
For \(p_\alpha\), the identities \(h=\alpha b_\alpha\tanh(b_\alpha x)\)
and \(h^{(2)}=h^2-h'\) give
\[
 h^{(2)}(x)=(1+\alpha^{-1})h(x)^2-\alpha b_\alpha^2 .
\]
Each \(p_\alpha\) is smooth, positive and symmetric, with exponential tails
and bounded scores and score derivatives. All the listed densities therefore
satisfy the noise conditions and \eqref{eq:optimal_condition}, which completes the classification.
\end{proof}

\end{appendix}

\end{document}